\documentclass[11pt]{article}
\usepackage{amsmath,amsfonts, amssymb,amsthm,thmtools,multicol,graphicx,tikz, enumitem}
\usepackage{makeidx}

\usepackage{hyperref}

\hypersetup{
    colorlinks = true,
    linkcolor = black,
    citecolor = blue,
    urlcolor = black,
}

\usepackage{cleveref}

\usepackage{geometry}
\newcommand{\eps}{\varepsilon}

\newcommand{\ZZ}{\mathbb{Z}}
\renewcommand{\Pr}{\mathbb{P}}

\newcommand{\cA}{\mathcal{A}}
\newcommand{\cB}{\mathcal{B}}

\newcommand{\cD}{\mathcal{D}}
\newcommand{\cF}{\mathcal{F}}
\newcommand{\cK}{\mathcal{K}}
\newcommand{\cG}{\mathcal{G}}
\newcommand{\cH}{\mathcal{H}}
\newcommand{\cE}{\mathcal{E}}
\newcommand{\cL}{\mathcal{L}}

\newcommand{\cJ}{\mathcal{J}}
\newcommand{\cS}{\mathcal{S}}
\newcommand{\cR}{\mathcal{R}}
\newcommand{\cP}{\mathcal{P}}
\newcommand{\cT}{\mathcal{T}}

\newcommand{\cW}{\mathcal{W}}

\newcommand{\EE}{\mathbb{E}}
\renewcommand{\Pr}{\mathbb{P}}

\newtheorem{prop}{Proposition}   
\newtheorem{lem}[prop]{Lemma} 
\newtheorem{theory}[prop]{Theorem} 
\newtheorem{cl}[prop]{Claim}
\newtheorem{remark}[prop]{Remark}
\newtheorem{obs}[prop]{Observation}

\newcommand{\inte}{\mathrm{o}}

\newcommand{\beq}[1]{\begin{equation}\label{#1}}
\newcommand{\enq}[0]{\end{equation}}

\usepackage{bbm}
\newcommand{\indic}[1]{\mathbbm{1}_{\{{#1}\}}}

\newcommand\bigpar[1]{\bigl(#1\bigr)}
\newcommand\Bigpar[1]{\Bigl(#1\Bigr)}
\newcommand\biggpar[1]{\biggl(#1\biggr)}
\newcommand\Biggpar[1]{\Biggl(#1\Biggr)}

\newcommand\Bigsqpar[1]{\Bigl[#1\Bigr]}
\newcommand\biggsqpar[1]{\biggl[#1\biggr]}
\newcommand\Biggsqpar[1]{\Biggl[#1\Biggr]}

\newcommand\bigcpar[1]{\bigl\{#1\bigr\}}

\newcommand\biggcpar[1]{\biggl\{#1\biggr\}}

\newcommand\bigabs[1]{\bigl|#1\bigr|}

\newcommand\ceil[1]{\lceil#1\rceil}

\newcommand\floor[1]{\lfloor#1\rfloor}

\newcommand{\plac}{x}

\title{On the Random Friend Tree}
\author{Tom Bohman%
\thanks{Department of Mathematical Sciences, Carnegie Mellon
University, Pittsburgh, PA 15213, USA. Email: {\tt tbohman@math.cmu.edu}. Research supported by NSF~grant DMS-2246907.},
Quentin Dubroff%
\thanks{Department of Mathematical Sciences, Carnegie Mellon
University, Pittsburgh, PA 15213, USA. Email: {\tt qdubroff@andrew.cmu.edu}.}, 
Lutz Warnke%
\thanks{Department of Mathematics, University of California, San Diego, La Jolla CA~92093, USA. E-mail: {\tt lwarnke@ucsd.edu}.  Research supported by NSF~CAREER grant~DMS-2225631 and NSF~grant DMS-2608194.}}
\date{\today}

\begin{document}
\maketitle
\begin{abstract}
The Random Friend Tree on vertex set $ \{1,2, \dots, n\}$ is generated by the 
following procedure. We begin with an edge joining vertices 1 and 2, and successively add vertices $3, \dots, n$. When vertex $i\ge3$ joins, we first choose a vertex $u$ from 
$ \{1, \dots, i-1\}$ uniformly at random, then choose a vertex $w$ uniformly at random from
the current neighbors of $u$, and finally attach the new vertex $i$ to $w$. 
While it has been established that the Random Friend Tree has features that distinguish
it from related models, such as the Uniform Random Recursive Tree and the 
Preferential Attachment Tree, we do not currently have a satisfactory asymptotic description of the Random Friend Tree.

Addario-Berry, Briend, Devroye, Donderwinkel, Kerriou, and Lugosi recently showed that the number of 
non-leaf vertices in the Random Friend Tree is bounded between $ n^{1/10}$ and $ n^{9/10}$ with 
high probability, and that the diameter of the tree is $ \Theta( \log n)$ with high probability. 
We improve on these bounds: to be precise, we improve the exponents in the upper and lower bounds on the number of non-leaf vertices and we improve the constants in the upper and lower bounds on the diameter. We also establish an anitconcentration result regarding the number of non-leaf vertices in the Random Friend Tree and resolve two questions of Addario-Berry et al.\ regarding the degree sequence of the Random Friend Tree. 
Our proofs use martingale arguments based directly on the evolution of the Random
Friend Tree, whereas Addario-Berry et al.\ use a coupling with generalized P\'olya Urns (and results of Janson regarding these urns). 
\end{abstract}

\section{Introduction}
The Random Friend Tree $T_n$ on $[n] = \{1,2, \dots, n\}$, introduced by Saram\"aki and Kaski \cite{SK}, 
is constructed recursively. We begin with $T_2$, which consists of vertices 1 and 2 joined
by an edge. Given $T_{n-1}$, the tree $T_n$ is obtained by choosing a uniform random vertex 
$U_n$ from $[n-1]$, choosing a uniform random neighbor $W_n$ of $U_n$, and then attaching vertex $n$ to $W_n$.
Thus vertex $n$ is attached to a `random friend' of a random vertex in $ T_{n-1}$. 
This model is related to the Uniform Random Recursive Tree, where new leaves attach to a uniform vertex of the current tree, and the Preferential Attachment Tree, where new leaves attach to a random existing vertex with probabilities proportional to the vertex degrees. Note that all three models are examples of random recursive trees constructed by attaching new leaves to a vertex obtained by sampling a uniform vertex of the existing tree and taking a random walk; in the Uniform Random Recursive Tree the new leaf attaches after a walk of length zero, in the RFT, the new leaf attaches after a walk of length one, and in the Preferential Attachment Tree the new leaf attaches after the walk has completely mixed.
While Preferential Attachment
Trees and Uniform Random Recursive Trees are relatively well understood (see \cite{P, BRST, BR, AF}), our understanding of the Random Friend Tree model is limited.

The first significant rigorous result on the Random Friend Tree is due to
Cannings and Jordan \cite{CJ}, who showed that 
whp\footnote{with high probability, meaning with probability tending to one as $n \rightarrow \infty$}\ almost all the vertices in the Random Friend Tree are leaves. This already distinguishes the Random Friend Tree from both the Preferential Attachment Tree and the Uniform Random Recursive Tree, as these
trees have a linear number of non-leaf vertices whp. The structure 
of the tree induced by the set of non-leaf vertices in the Random Friend Tree is difficult to analyze, and further development of our understanding of this object is the central focus of this work. We define the random variable $ X(n)$ to be the number of vertices in $T_n$ that have degree at least 2. We refer to the subgraph of $T_n$ spanned by this set of vertices as the {\bf inner tree},
which we denote $I_n$. For non-negative integers $i,j$ such that $ i +j \ge 2$ we define $ X_{i,j}(n)$ to be the number of vertices in $ I_n$ that have
$i$ leaf neighbors in~$T_n$ and $j$ non-leaf neighbors in~$T_n$. Of course, we have
\[ X(n) = | I_n| = \sum_{i,j} X_{i,j}(n).\]
The 
set of leaf-neighbors of a vertex $ v \in I_n$ is denoted $L_n(v)$.

Note that $ \sum_i X_{i,0}(n) = 0 $ as soon as the tree has two vertices of degree at least $2$; that is, as soon as~$ T_n$ is not a star. We note in passing that $ T_3$ is a star, and, if $n\ge 4$, then the event that $ T_n$ is a 
star is the event that $U_k$ is not the center of the star for $k=4, \dots, n$. Thus, the probability that $T_n$ is a star is $ 2/(n-1)$. Furthermore, if $ n \ge 4$, then 
the inner tree grows at step $n$ only if $ U_n \in I_{n-1}$. 
Thus, by coupling with the classical P\'olya Urn we have
$\Pr( |I_n| \le i) = \Omega(i/n)$. This fact creates some complications for the analysis, as it dictates that bounds on the probability of `bad' events that contain this event are larger than $n^{-1}$, and this precludes the crude use of union bounds that take unions over the $n$ steps of the process.

The $X(n) = o(n)$ whp result of Cannings and Jordan \cite{CJ} was recently 
improved by Addario-Berry, Briend, Devroye, Donderwinkel, Kerriou, and Lugosi~\cite{ABDDKL}, 
who showed that typically $ n^{0.1} < X(n) < n^{0.9}$. 
Our first result is an improvement on these bounds.
\begin{theory}[Size of inner tree]\label{theory:inner}
The number $X(n)$ of vertices of the inner tree~$I_n$ (which contains all vertices of the random friend tree~$T_n$ with degree at least two) satisfies, eventually almost~surely, 
\begin{equation}\label{eq:theory:inner}
n^{0.43} < X(n) < n^{0.64}.
\end{equation}
\end{theory}
\noindent 
To clarify: eventually almost surely means that with probability one there is a random~$N_0$ such that estimate~\eqref{eq:theory:inner} holds for all $n \ge N_0$. 
Crucially, this is a statement about the typical behavior of the entire evolution of the random friend tree~$(T_n)_{n \ge 3}$, which is significantly stronger than making a whp statement about one particular random friend tree~$T_n$. See Appendix~\ref{sec:eas} for details on this point.
Whereas the argument of Addario-Berry et al.~\cite{ABDDKL} relies on a coupling with generalized P\'olya Urns and results of Janson regarding these urns, our proof of Theorem~\ref{theory:inner} 
uses self-contained martingale arguments based on the Random Friend Tree $T_n$ itself.
    Krapivsky and Redner \cite{KR} suggest, based on numerical evidence, that typically $X(n) \approx n^\mu$ with $\mu \approx 0.566$. Determining whether or not $X(n)$ is concentrated in this way remains an interesting open question, and determining the actual polynomial growth rate appears to be quite challenging (even a convincing heuristic for the growth rate would be progress).

The `imbalance' of the Random Friend Tree is another feature that distinguishes it from the Preferential Attachment Tree and the Uniform Random Recursive Tree. Define the imbalance of a tree $T$ to be the difference between the sizes of the two color classes in a proper 2-coloring of the vertices of $T$. In the Random Friend Tree, the color of vertex $i$ is the same as the color of the vertex $ U_i$, and therefore the imbalance of $T_n$ has a uniform distribution as dictated by the natural coupling with the classical P\'olya Urn. The other trees discussed here have the property that a new vertex has the opposite color of the randomly chosen vertex to which the new vertex attaches. This leads to a concentration of the imbalance around 0 for these trees. This urn-type behavior, as well as numerical experiments, suggest that the Random Friend Tree exhibits anticoncentration phenomena. Our next result shows that this is indeed the case. We show that $X(n)$ is not contained in any interval of bounded multiplicative width w.h.p.
\begin{theory}[Anticoncentration of inner tree size]\label{theory:anti}
For any $C$ there are $n_0$ and $\delta > C^{-O(1)}$ such that for any sequence $(a_n)_{n \ge 0}$ and $n \ge n_0$,
\[\Pr(X(n) \not\in [a_n, C a_n]) > \delta. \]
\end{theory}

The proof of Theorem~\ref{theory:inner} requires a lemma which settles a question raised 
by Addario-Berry et al. 
Indeed, defining $X_{\geq d}(n)$ as the number of vertices of $T_n$ with degree at least $d$, Addario-Berry et al.\ ask if $X_{\ge d}(n)$ is at most 
$X(n)/f(d)$ w.h.p., where $f(d)$ tends to infinity with $d$ (see Section~7 of~\cite{ABDDKL}).
The following result shows that this natural tail-bound indeed holds.
\begin{lem}[Degree tail-bound]\label{lem:large} If $d$ is a sufficiently large constant, then the number~$X_{\geq d}(n)$ of vertices of the random friend tree~$T_n$ with degree at least $d$ satisfies, eventually almost~surely, 
\begin{equation}\label{eq:Xkbound} 
X_{\geq d}(n) \le  X(n) \cdot 8/\sqrt{\log d}.
\end{equation}
\end{lem}
\noindent
The term $\sqrt{\log d}$ in the denominator of \eqref{eq:Xkbound} could be improved somewhat, but we did not include this since the truth seems likely to be polynomial in~$d$. 
 
Addario-Berry et al.\ also asked for a high probability lower bound on the number of vertices of degree $d$ in $ T_n$ (see Section~7 of~\cite{ABDDKL}). 
In line with the normalized power law degree distribution predicted in \cite{KR}, the next result shows that the number $X_{d}(n)$ of vertices in $T_n$ of degree $d$ is a constant fraction of $X(n)$, where the constant depends polynomially on $d$, thereby answering the question of Addario-Berry et al.
\begin{theory}[Degree lower bound]\label{theory:degree sequence}
There are constants~$c,C>0$ such that the following holds. 
If $d \ge 3$ is a  fixed constant, then the number~$X_{d}(n)$ of vertices of the random friend tree~$T_n$ with degree $d$ satisfies, eventually almost~surely, 
\begin{equation}\label{eq:theory:degree sequence}
X_{d}(n) \ge X(n) \cdot c/d^{C}.
\end{equation}
\end{theory}
\noindent
The proof of~\eqref{eq:theory:degree sequence} inductively establishes a lower bound on the number $X_{i,1}(n)$ of vertices of $T_n$ with $i$ leaf neighbors and $1$ non-leaf neighbor (which is a subset of all vertices with degree~$i+1$). 

Addario-Berry et al.~\cite{ABDDKL} also showed that the diameter of $T_n$ typically satisfies ${(1-o(1)) \log n} \le {\rm diam}(T_n) \le {(4e + o(1)) \log n}$. We obtain the following improved bounds. 
\begin{theory}[Diameter]\label{theory:diameter}
Setting ${\eps(n)= (\log n)^{-1/3}}$, the diameter ${\rm diam}(T_n)$ of the random friend tree~$T_n$ eventually almost~surely satisfies  
\[
\bigpar{\tfrac{4}{3} - \eps(n)} \log n \le  {\rm diam}(T_n) \le \bigpar{2e + \eps(n)}\log n.
\]
\end{theory}
\noindent
Let $R_n$ be the Uniform Random Recursive Tree on $n$ vertices.
In~\cite{ABDDKL} a coupling of $T_n$ and $R_n$ was constructed under which ${\rm diam}(T_n) \leq {2 \cdot {\rm diam}(R_n)}$. 
Our main innovation is a more careful coupling under which $I_n$ is a subtree of $R_n$. 
This guarantees ${\rm diam}(T_n) \leq {2+ {\rm diam}(R_n)}$, and the upper bound in \Cref{theory:diameter} follows from results on the diameter of $R_n$ due to Addario-Berry and Ford \cite[Corollary 1.3]{AF}, along with a union bound argument along a carefully chosen sequence of steps~$n_j$. 
While the coupling (which is defined in Section~\ref{sec:coupling}) is simple, it may be of independent interest, and more detailed study of this coupling may lead to further progress on the Random Friend Tree.

The remainder of the paper is organized as follows. In the next section we establish
some preliminaries that are used throughout the rest of the paper. This includes a 
general framework for some of our martingale arguments. We proceed to our
results on the diameter in Section~\ref{sec:Diameter}, and the proof of Lemma~\ref{lem:large} in Section~\ref{sec:LargeDegree}. The
results in both of these sections are then used in the proof of the lower bound in Theorem~\ref{theory:inner}, which is proved in Section~\ref{sec:SizeInnerTree}. We prove \Cref{theory:anti}, which relies (weakly) on a result from \Cref{sec:SizeInnerTree}, in \Cref{sec:anti}. 
In Section~\ref{sec:degreesequence} we then give the proof of Theorem~\ref{theory:degree sequence}, which uses a key fact from the proof of the lower bound given in Theorem~\ref{theory:inner}, but is otherwise independent of Sections~\ref{sec:Diameter}-\ref{sec:SizeInnerTree}.
Section~\ref{sec:SizeInnerTree:Upper} closes the paper with a self-contained proof of the upper bound in Therorem~\ref{theory:inner}, that is, a proof which is independent of all earlier sections.

\section{Preliminaries} \label{sec:pre}

The preliminary discussion and results in this section serve three goals: 
(i)~We collect two alternative ways of viewing the Random Friend Tree that will be useful in our analysis; these are individualized randomness and positional randomness defined below. (ii)~We apply these new perspectives to prove a few initial results, most notably \Cref{lem:small versus large}, \Cref{lem:m versus X}, and \Cref{eq:intsteps}, that are used several times in the paper. (iii)~We define two probabilistic devices that recur throughout the paper; these are the secondary time variable and the concept of a barrier.

Note that $ T_3$ is deterministically a path with two edges, and thus $I_3$ consists of a single vertex. The single vertex in $I_3$ enters the inner tree with two leaf neighbors and no inner-tree neighbor. All vertices that join the inner tree at steps $k \ge 4$ join with one leaf neighbor and one inner-tree neighbor. We generally focus on the latter case, accounting for the special vertex in $ I_3$ when necessary.

We occasionally abuse notation by using $ X_{i,j}$ for both the set of vertices with degree profile $ (i,j)$ and the number of such vertices.

Let~$(\cF_n)_{n \ge 3}$ be the natural filtration generated by the random friend tree process (which includes all the information about the random choices of $U_k$ and $W_k$, as usual), so that $T_n$ is $\cF_n$-measurable. 

\subsection{Extended inner tree and secondary time variable}\label{sec:pre:time}
In order to track the progress of the inner tree, we introduce a secondary time variable.
It is based on the {\bf extended inner tree $Z(n)$}, which is the subgraph of $T_n$ spanned by the inner tree and the leaves attached to vertices in $ X_{1,1}(n)$. 
Introducing $i_0=3$ for mathematical convenience, define
\begin{equation}\label{def:secondary}
i_{j+1}=\inf\bigl\{n > i_j: \ U_n \in Z(n-1)\bigr\} \quad \text{ and } \quad \cG_j = \cF_{i_j}.
\end{equation}
In words, the $ 3<i_1 < i_2< \dotsm$ denote the steps in which the first chosen vertex lies in the extended inner tree. 
For later reference we write 
\begin{equation}\label{def:tn}
t(n)=\bigabs{\bigcpar{ 4 \le k \le n: \: U_k \in Z(k-1)}} =\max\bigcpar{j \ge 0: \:i_j\le n}.
\end{equation}
Hence $t(n)$ records the number of extended inner tree steps up to step $n$, 
while $i_j$ is the step at which secondary time $j$ is reached.
Intuitively, $t(n)$ will allow us to make sharp concentration statements that do not need to take into account the relatively likely event that $ t(n)$ is small.  
\begin{lem}\label{lem:t:X:lower}
We have
\begin{equation}\label{eq:lem:t:X:lower}
\lim_{N \to \infty} \Pr\bigpar{\exists n \ge N : \min\{t(n),X(n)\} \le 1.1 \log n} = 0.
\end{equation}
\end{lem}
\begin{proof}
We have $t(n) \ge X(n)-1$, since $X(3)=1$ and each increase of $X$ requires $U_k\in I_{k-1}\subseteq Z(k-1)$ and thus is counted by $t(n)$.
Furthermore, we have $X(n) \ge {\rm diam}(T_n)-1$, since a longest path in $T_n$ contains ${\rm diam}(T_n)-1$ non-leaf vertices. 
For large enough~$N$ we thus have 
\[
\Pr\bigpar{\exists n \ge N: \min\{t(n),X(n)\} \le 1.1 \log n} \le
\Pr\bigpar{\exists n \ge N:{\rm diam}(T_n) \le 1.25 \log n} ,
\]
which tends to~$0$ as $N \to \infty$ by \eqref{eq:theory:diameter:pr}.
\end{proof}
Note that $i_1$ is the first step at which $ T_n$ is not a star. Furthermore, if $n \ge i_1$ then 
\[ |Z(n)| =X(i_{t(n)}) + X_{1,1}( i_{t(n)}) . \] 
The $i_j$ are stopping times, so $(\cG_j)_{j \ge 0}$ is a filtration.
Note that $Z(i_{j+1}-1)=Z(i_j)$. 
Furthermore, we have 
\[
\Pr(U_{k+1}=v \mid \cF_k, \: U_{k+1} \in Z(k)) = \frac{1}{|Z(k)|} \qquad \text{ for every $v \in Z(k)$.}
\]

We say that a sequence~$A(n)$ of $\cF_n$-measurable random variables 
is {\bf determined by the extended inner tree} if $A(k) = A(k-1)$ whenever $ U_{k} \notin Z(k-1)$, i.e., it remains unchanged when the chosen vertex~$U_k$ is not part of the extended inner tree.

\subsection{Barriers}
Suppose $A$ and $B$ are sequences of random variables determined by the extended inner tree, and that~$\cE_k$ is a sequence of $\cF_k$-measurable events. 
Given a constant $c$, we then say that $A$ has an {\bf ${\cE_k}$-lower-barrier at~$cB$} if 
\begin{equation}
\label{eq:barrier definition}
\EE[ \Delta( A - cB) \mid \cF_k, \: U_{k+1} \in Z(k)] \ge 0 \quad \text{ on } \quad \text{$A(k) < cB(k)$ and $\cE_k$},
\end{equation}
where $ \Delta R = R(k+1) - R(k)$. 
We similarly say that $A$
has an {\bf $\cE_k$-upper-barrier at $cB$} if
\begin{equation}
\label{eq:barrier definition:upper}
\EE[ \Delta( A - cB) \mid \cF_k, \: U_{k+1} \in Z(k)] \le 0 \quad \text{ on } \quad \text{$A(k) > cB(k)$ and $\cE_k$}. 
\end{equation}
If the corresponding condition holds without the auxiliary events~$\cE_k$, then we simply say that $A$ has a {\bf lower barrier at~$cB$}, or $A$ has an {\bf upper barrier at~$cB$}, respectively. 
\begin{lem}
\label{lem:barrier}
Assume that~$A$ has an {\bf ${\cE_k}$-lower-barrier at~$cB$}, 
that $A$ and $B$ both have bounded one-step changes, and that $|A(3)|$ and $|B(3)|$ are bounded.
Then, for all sufficiently large~$T$, 
\begin{equation}\label{eq:lem:barrier}
\Pr \Biggl(\exists t \ge T \text{ such that } A(i_t) < cB(i_t) - t^{3/4} 
\text{ and } \bigcap_{i_{\ceil{\sqrt{t}}} \le k \le i_t} \cE_{k} 
\Biggr) \le e^{-\Omega(\sqrt{T})}.
\end{equation}
\end{lem}
\begin{remark}\label{rem:barrier:event}
In some applications the auxiliary events~$\cE_k$ might not hold in early steps of the process. 
For this reason~\eqref{eq:lem:barrier} only requires the 
events~$\cE_{k}$ to hold for~${k \ge i_{\ceil{\sqrt{t}}}}$.
\end{remark}
\begin{remark}\label{rem:barrier}
For {\bf ${\cE_k}$-upper-barriers at~$cB$}, under the same
boundedness assumptions, inequality~\eqref{eq:lem:barrier} holds with $A(i_t) < cB(i_t) - t^{3/4}$ replaced by $A(i_t) > cB(i_t) + t^{3/4}$. 
This follows by applying Lemma~\ref{lem:barrier} with
$A,B$ replaced by $-A,-B$.
\end{remark}
\begin{proof}
Let $D(k) := A(k) - c B(k)$, $r:=\ceil{\sqrt{t}}$, and  $\Gamma_t := \bigcap_{i_r \le k \le i_t} \cE_{k}$. 
Choose a constant $K\ge1$ with $|D(i_0)|\le K$ and $|\Delta D|\le K$.
Note that $D(i_r) \ge -K(r+1)$. 
Henceforth take $t$ sufficiently large such that $K(r+1)\le t^{3/4}/2$.
For $0 \le s \le t$, let ${\mathcal B}_{s}$ denote the event that $D(i_s) \ge -K(r+1)$, $D(i_t) < - t^{3/4}$, and $D(i_\ell) < 0$ for $ \ell = s, \dots, t-1$. 
Then $D(i_t)<-t^{3/4}$ implies that~$\cB_s$ holds for some $r \le s < t$ (the last $s\in[r,t]$ with $D(i_s)\ge -K(r+1)$ satisfies $D(i_s)\le D(i_{s+1})+K<-Kr<0$). 
Hence
\begin{equation}\label{eq:barrier:UB}
\Pr\bigpar{D(i_t) < -t^{3/4} \text{ and } \Gamma_t} \le 
\Pr\bigpar{{\mathcal B}_{s} \cap \Gamma_t \text{ for some $r \le s < t$}} .
\end{equation}

To estimate~\eqref{eq:barrier:UB}, fix $r \le s< t$. 
We define the stopping time~$\tau$ as the smallest $k \ge i_s$ such that either $D(k) \ge 0$ holds or the event $\cE_k$ does not hold (with the convention that $\tau=\infty$ if no such $k$ exists). 
We now introduce the stopped sequence $M(\ell):=D({\min\{i_\ell,\tau\}})$ for $\ell\ge s$.  
We claim that~$M(\ell)$ is a submartingale  with respect to $\cG_\ell=\cF_{i_\ell}$. 
To see this, fix $\ell \ge s$ and condition on $i_{\ell+1}=k+1$, which enforces $U_{k+1} \in Z(k)$. 
Between steps~$i_\ell$ and~$k$ the quantity $D$ remains unchanged, so that
\begin{equation}\label{eq:barrier:increment}
M(\ell+1)-M(\ell) = \indic{\tau > k}\bigpar{D(k+1)-D(k)}.
\end{equation}
On $\tau>k$ we have $D(k)<0$ and $\cE_k$ holds, so the lower-barrier condition~\eqref{eq:barrier definition} applies. 
Since $\indic{\tau>k}$ is $\cF_k$-measurable, the tower property therefore gives
\begin{equation*}
\begin{split}
& \EE[M(\ell+1)-M(\ell)  \mid \cG_\ell, \: i_{\ell+1}=k+1] \\
& \quad = \EE\bigl[\indic{\tau > k} \EE[ D(k+1)-D(k) \mid \cF_k, \: U_{k+1} \in Z(k) ] \: \bigl| \:  \cG_\ell, i_{\ell+1}=k+1\bigr] \ge 0. 
\end{split}
\end{equation*}
Averaging over $i_{\ell+1}$ then implies the desired nonnegative drift $\EE[M(\ell+1)-M(\ell) \mid \cG_{\ell}]  \ge 0$, as claimed. 
On $\cB_s\cap\Gamma_t$ we have $\tau \ge i_t$, 
so using $K(r+1) \le t^{3/4}/2$  
it follows that  
\[
{M(t)-M(s)} = {D(i_t)-D(i_s)} < {-t^{3/4}+K(r+1)} \le {-t^{3/4}/2} .
\]
By~\eqref{eq:barrier:increment} and $|\Delta D|\le K$,  the one-step changes of $M(\ell)$ are bounded by the constant~$K$. 
Applying a variant of Azuma-Hoeffding for submartingales (see, e.g.,~\cite[Remark~10]{W2016TBD}, applied to the supermartingale~${-M(\ell)}$) to~$M(\ell)$ yields 
\begin{equation}\label{eq:barrier:UB:term}
\Pr\bigl( \cB_{s} \cap \Gamma_t \bigr) \le
\Pr\Bigpar{M(t) < M(s)-t^{3/4}/2}
\le \exp\left\{ -   \frac{\Omega(t^{3/2})}{(t-s)K^2}\right\} \le e^{ -\Omega( \sqrt{t})}.
\end{equation}

Finally, for sufficiently large~$T$, in view of~\eqref{eq:barrier:UB} and~\eqref{eq:barrier:UB:term} the desired inequality~\eqref{eq:lem:barrier} follows by taking the union bound over all integers~${t \ge T}$ and ${r \le s < t}$. 
\end{proof}

\subsection{Individualized Randomness}\label{sec:ind}
Here we develop an alternative presentation of the process that generates the random friend tree. This presentation provides bounds on the probability that a particular vertex $v$ has $k$ neighbors in $ I_n $ before $v$ reaches degree $d$. Furthermore, this bound is independent of the evolution of the tree up to the point at which $v$ joins the inner tree.

We say that step $n\ge 4$ in the formation of the random
friend tree is an {\bf internal step} if both $U_n$ and $W_n$ are in $I_{n-1}$. 
Note that if we condition on $T_{n}$ then the probability that
step $n+1$ is an internal step is
\[ \frac{1}{n} \sum_{v \in I_n} \frac{ d_{T_n}(v) - L_n(v)}{ d_{T_n}(v)}.\]
(Here $d_{T_n}(v)$ is the degree of $v$ in $T_n$ and $L_n(v)$ is the number of leaves attached to $v$ in $T_n$.) A step that is not an internal step is an {\bf external step}. Note that if step $n$ is an external step then exactly one of $U_{n}$ and $W_{n}$ is in $I_{n-1}$; 
this vertex is the {\bf location} of the external step. Before we form our tree we generate some randomness at each vertex; in particular,
for each integer $i$ we generate an iid sequence $E_{i,1}, E_{i,2}, \dots $ of uniform $[0,1]$ variables. Given the random friend tree $T_n$, we generate $T_{n+1}$ as follows.
\begin{enumerate}
\item Determine whether or not step $n+1$ is an internal step. 
\item If step $n+1$ is an internal step, then take that step according to the appropriate conditional distribution.
\item If step $n+1$ is an external step, then we choose 
the location $x$ of this step.  
Note that for each vertex $x \in I_n$ the probability that $x$ is the location of step $n+1$ is proportional to
\[  \varphi_n(x) := L_n(x) + \frac{ L_n(x)}{ d_{T_n}(x) }. \]
Note that if $ L_n(x)=0$ then the probability that $x$ is the location of an external step $n+1$ is 0.
\item Take the external step at $x$ using the variable  $E_{x,\ell}$ where $ \ell - 1$ is the number of external steps that have been taken at $x$ before step $n+1$. To be precise, we add a new leaf attached
to $x$ if and only if
\[E_{x,\ell} < \frac{ L_n(x)}{ \varphi_n(x) } = \frac{ d_{T_n}(x)}{ d_{T_n}(x) + 1 } .\]
We partition the interval $ \left[ \frac{L_n(x)}{  \varphi_n(x)}  , 1\right] $ into $ L_n(x)$ intervals of length $ 1/ ( d_{T_n}(x)\varphi_n(x))$ and attach a leaf to the $ j^{\rm th}$ leaf neighbor of $x$ if $E_{x,\ell}$ lies in the $j^{\rm th}$ interval.
    \end{enumerate}

One important property of this presentation of the process is that $ E_{v,1}, E_{v,2}, \dots $ give an a priori upper bound on the probability that each external step located at $v$ produces a new internal neighbor of $v$. Indeed, if no internal move adds a leaf at $v$ in the steps up to $n$ then we can simply read the evolution of the neighborhood of $v$ conditioned on the number of external steps at $v$ out of the sequence $ E_{v,1}, E_{v,2}, \dots $. Furthermore, if internal steps do add leaves to $v$ then this reduces the probability that each external step at $v $ adds a new internal neighbor to $v$. Thus, the information that we read out of the sequence  $ E_{v,1}, E_{v,2}, \dots $ is an upper bound on the number of internal neighbors of $v$.

Now we use this presentation to prove two lemmas regarding the long-range degree structure of the inner tree. We define the {\bf external trajectory} $\cT_v \in \{ L,R,*\}^{\mathbb N}$ of a vertex $v$ using the
sequence $ E_{v,1}, E_{v,2}, \dots$. (Informally, this external trajectory is the trajectory of the vertex $v$ if we assume that no internal move ever adds a leaf at $v$; an $R$ corresponds to a step in which an external move would add a new leaf attached to $v$ and an $L$ corresponds to a step in which an external move would convert a leaf connected to $v$ to a new vertex in the inner tree.) We define $\cT_v \in \{ L,R,*\}^{\mathbb N}$ inductively: the first entry of $ \cT_v$ is $L$ if $ E_{v,1} \in (2/3, 1]$, and it is $R$ otherwise. If there is $i \ge 1$ such that the first $i$ entries of $ \cT_v$ contain $j$ entries equal to $R$ and $j + 1$ entries equal to $L$, then the remaining entries of $\cT_v$ are $*$. If $ i \ge 1$ and the first $i$ entries of $ \cT_v$ contain $j$ entries equal to $R$ then the $(i+1)^{\rm st}$ entry is $ L$ if $ E_{v,i+1} > 1- \frac{1}{j+3} = 1 - \frac{1}{d+1}$ and is $R$ otherwise, where we use $d$ to denote the degree of $v$ according to the external trajectory. The degree of vertex $v$ begins at 2 and increases each time there is an $R$ in the external trajectory; thus $d = j +2$.

We  say that a vertex $v$ is {\bf small} if $ L_n(v) < d_{T_n}(v)/2$ for some $n$ in which $v \in I_n$. 
If a vertex $v$ is not small then $v$ is {\bf large}. 
We say that a vertex is {\bfseries potentially small}  if its external trajectory  $\cT_v$  has a prefix in which twice the number of left moves exceeds the number of right moves, i.e., $2$($\#$L's) $> \#$R's. 
We use the convention that the first inner-tree vertex of~$I_3$ is small and potentially small.  
Note that small implies potentially small. 
The point for this somewhat technical definition is that $(E_{v,\ell})_{\ell \geq 1}$ determines whether $v$ is potentially small, but not small (since leaves added at $v$ in internal steps could prevent a potentially small vertex from ever becoming small).
\begin{lem} 
\label{lem:small}
There is a constant $ \delta >0$ such that the 
probability that a vertex $v \not\in I_3$ is potentially small is less than $ 3/5 - \delta$. 
\end{lem}
\begin{proof}
By definition, $v$ is potentially small if there is a prefix of $\cT_v$ in which  twice the number of L's exceeds the number of R's. The first such prefix cannot have length divisible by~$3$. 
For $ \ell \ge 0$ let $ \cA_\ell$ be the event that twice the number of L's exceeds the number of R's for the first time at step $ 3 \ell +1$ and let $ \cA_\ell'$ be the event that twice the number of L's exceeds the number of R's for the first time at step $ 3 \ell + 2$.

    By the Ballot Theorem (see e.g.\ \cite{ballot}), the number of sequences of $2\ell$ R's and $\ell$ L's with the property that each initial sequence has at least twice as many R's as L's is
    \[ \frac{1}{2 \ell+1} \binom{3 \ell}{\ell}.\]
    The probability of a trajectory in the event $ \cA_\ell$ is maximized when the L's come as early as possible. Thus the probability of each trajectory in the event is at most
    \[ \frac{2}{ 2 \ell +2}  \left( \prod_{a=2}^{\ell+1} \frac{1}{2a+1} \right) \frac{1}{2 \ell+3}.\]
Thus,
\[ \Pr( \cA_\ell) \le \frac{6}{ (2 \ell +1)( 2 \ell +2)( 2 \ell +3)} \binom{3 \ell}{\ell} \frac{ 2^{\ell+1} (\ell+1)!}{ (2 \ell+ 3)!}.\]
Note that for $\ell = 0$ the r.h.s.\ above is $1/3$, for $\ell = 1$ it is $1/50$, and each term is smaller than the last by a factor of $\frac{3(3\ell + 2)(3\ell + 1)}{(2\ell+5)^2(2\ell + 4)} < 1/3$, so
    \[\sum_{\ell \geq 0} \Pr( \cA_\ell) < 1/3 + 3/100.\]
    Similar reasoning establishes
    \[ \Pr( \cA_\ell') \le \frac{12}{ (2 \ell +2)( 2 \ell +3)( 2 \ell +4)} \binom{3 \ell+1}{\ell} \frac{ 2^{\ell+1} (\ell+1)!}{ (2 \ell+ 3)!},\]
    which evaluates to $1/6$ if $\ell = 0$, to $2/75$ if $\ell = 1$, and each term is smaller than the last by a factor of $\frac{3(3\ell + 4)(3\ell + 2)}{(2\ell+5)^2(2\ell + 6)} < 1/3$, so
    \[\sum_{\ell \geq 0} \Pr( \cA_\ell') < 1/6 + 3/75.\]
We find 
\[\Pr(\text{$v$ is potentially small})\leq \sum_{\ell \geq 0} \bigpar{\Pr( \cA_\ell) + \Pr( \cA_\ell')}< 1/2 + 0.07,\]
completing the proof of Lemma~\ref{lem:small} with $\delta = 0.03$.  
\end{proof}

Let $S(k)$ denote the set of vertices $v \in I_k$ that satisfy $ L_k(v) < d_{T_k}(v)/2$, i.e.\ the vertices that are small in step~$k$.
For $M \in {\mathbb Z}^+$ we define $ \cE_{M,k}$ as the event that $X(k) \ge M$ and $|S(k)|>\tfrac{3}{5}X(k)$, and then define $\cE_{M} = \bigcup_{k \ge 3}\cE_{M,k}$. 
Using arguments based on stochastic domination and the Chernoff bound we obtain the following. 
\begin{lem} \label{lem:small versus large} If $M$ is sufficiently large, then
\[ \Pr( \cE_{M} ) \le e^{ -\Omega\left( M \right)}. \]
\end{lem}
\begin{proof}
Among the first $r$ vertices that enter the inner tree, let $Y_r$ count the number of them that are potentially small. 
With the convention that the unique vertex of~$I_3$ is always small and potentially small, 
every vertex $v \in S(k)$ is potentially small, so we have $|S(k)| \le Y_{X(k)}$. 
Using Lemma~\ref{lem:small} it follows that $Y_r$ is stochastically dominated by $\mathrm{Bin}(r-1,q)+1$, where $q:=3/5-\delta$ (when the $j$-th vertex~$w_j$ enters the inner tree, $(E_{w_j,\ell})_{\ell \geq 1}$ has not yet been inspected, so the conditional probability of being potentially small is always at most $q$).
Since~$\cE_M$ implies that $|S(k)| \ge \tfrac{3}{5}X(k)$ and $X(k) \ge M$ for some step~$k \ge 3$, a routine union bound argument gives
\begin{equation}\label{eq:EM:domination}
\begin{split}
\Pr( \cE_{M} ) & \le \sum_{n \ge M}\Pr(\exists k \ge 3 \text{ such that } Y_{X(k)} \ge \tfrac{3}{5}X(k) \text{ and } X(k) = n)\\
& \le \sum_{n \ge M}\Pr\bigl(\mathrm{Bin}(n-1,3/5-\delta)+1 \ge \tfrac{3}{5}n\bigr) \le \sum_{n \ge M}e^{-\Omega(n)} \le e^{-\Omega(M)},
\end{split}
\end{equation}
completing the proof of Lemma~\ref{lem:small versus large}.
\end{proof}

\subsection{Positional randomness}
Here we establish a second alternate presentation of the process. This presentation
is closely related to
the individualized randomness formulation as it focuses on the external steps of the process, but here we are interested in what happens to vertices with particular degree profiles (rather than what happens to individual vertices).

We define the {\bf position} of a vertex $v \in I_n$ to be the ordered pair $ (i,j)$ where
$i = L_n(v)$ and $j = d_{ I_n}(v)$. Thus, a vertex 
$v$ is at position $ (i,j)$ in $ T_n$ if $v$ contributes to $ X_{i,j}(n)$.
Recall that each vertex $v$ that joins $ I$, except for the unique vertex of~$I_3$, enters at position $(1,1)$. 
The vertex $v$ then passes through some collection of positions in ${ \mathbb Z}_{\ge 0} \times {\mathbb Z}_{> 0}$. When a leaf is added to $v$, the position of $v$ moves one step to the 
right. When $ U_n = v$ and $ W_n$ is a leaf attached to $v$ in $ T_{n-1}$ then one of the leaf neighbors of $ v$ joins $ I$ and the position of $v$ moves up one and left one. The positional presentation of the process is designed to establish concentration of the number of moves out of a position $ (i,j)$ of each type during external steps.

The positional presentation of the process is as follows. For each integer pair $(i,j)$ such
that $ i,j > 0 $ we generate an iid sequence of variables $F_{i,j,1}, F_{i,j,2}, \dots $ where $ \Pr( F_{i,j, \ell} = R) = \frac{i+j}{ i+j+1} $ and $ \Pr( F_{i,j, \ell} = L) = \frac{1}{i +j +1}$. Given the random friend tree $T_n$, we generate $T_{n+1}$ as we do in the individualized randomness section, but here we replace the last step with the following:
\begin{enumerate}
\item[4'.] Take the external step at $x$ using the first unused variable in the sequence $ F_{i,j,1} , F_{i,j,2}, \dots$ where $ (i,j)$ is the position of $x$. If $F$ is the next variable in the sequence, then we add a new leaf attached to $x$ if and only if $ F = R$ and attach a leaf 
to a uniform random leaf adjacent to $x$ in $ T_n$ if $F =L$.
(N.b. If $ F = R$ then the position of $x$ moves from $ (i,j)$ to $ (i+1,j)$, and if $ F = L$ the position of $x$ moves from $ (i,j)$ to $( i-1, j+1)$.)
\end{enumerate}

For $M \in {\mathbb Z}^+$
define $\cL_{i,j,M}$ to be the event that there exists $k$ such that
\beq{eq:posdef} (i+j) \left| \{ a \le k: F_{i,j,a} = L \} \right| > 
\left| \{ a \le k: F_{i,j,a} = R \} \right| + \max \left\{ M,  k^{3/4} \right\}. \enq
A straightforward application of the Chernoff bound implies the following.
\begin{lem} \label{lem:positional}
We have 
\beq{eq:positional}
\Pr( \cL_{i,j,M} ) \le e^{ -\Omega\left( M^{1/2} \right)}.
\enq
\end{lem}

\subsection{Preliminary bounds relating $ X(k)$ and $ t(k)$}
Much of our analysis is focused on the steps in the sequence $ 3< i_1 < i_2 < \dots$ which
are defined to be the steps in which $U_{k} \in Z(k-1)$, i.e.\ in which $ U_k$ is either in $ I_{k-1}$ or is a leaf adjacent to a vertex in $ X_{1,1}(k-1)$. 
Recall further that $ t(n)$ is the largest index $j$ such that $ i_j \le n$; in other words, $t(n)$ is the number of steps $ 4 \le k \le n$ such that $ U_k$ is in the extended inner tree. Many of our arguments require estimates for $ X(n)$ and related random variables in terms of $ t(n)$. We gather some preliminary estimates of this form here.

We define $ m(n)$ to be the number of internal steps up to step $n$; recall that these are the steps in which both $U_k$ and $W_k$ are in the inner tree.
\begin{lem}\label{lem:m versus X}
We have 
\begin{equation}\label{eq:intsteps}
\lim_{N \to \infty} \Pr( \exists n \ge N \text{ such that } m(n) > 5 X(n) ) = 0.
\end{equation}
\end{lem}
\begin{proof}
Let $J := \floor{\log N}$, $T:= \floor{J/12}$ and $M=\floor{\log T}$. 
We restrict our attention to steps of the process in which the
first vertex chosen is in the inner tree. 
Let $3<i'_1 < i'_2< \dotsm$ be the steps~$k$ in which $U_k \in I_{k-1}$. 
Note that $ i'_1, i'_2, \dots$ is a subsequence of the sequence $ i_1, i_2, \dots$, which is the sequence of steps in which $ U_k \in Z(k-1)$. 
Introducing $i'_0=3$, define
\[
\cG'_{j}=\cF_{i'_j} .
\]
The $i'_j$ are stopping times, so $(\cG'_j)_{j \ge 0}$ is a filtration. 
For later reference we write 
\begin{equation}\label{def:tnprime}
t'(n)=\bigabs{\bigcpar{ 4 \le k \le n: \: U_k \in I_{k-1}}} =\max\bigcpar{j \ge 0: \:i'_j\le n}.
\end{equation}
Hence $t'(n)$ records the number of inner tree steps up to step $n$, 
while $i'_j$ is the step at which inner tree time $j$ is reached.
Each step $i'_j$ increases exactly one of $X$ and $m$ by one, 
whereas `skipped' steps with $U_{k} \not\in I_{k-1}$ change neither quantity. 
Since $X(3)=1$ and $m(3)=0$, we have 
\begin{equation}\label{eq:j:identity}
j = X(i'_j)+m(i'_j)-1.
\end{equation}

Recall $ \cE_M = \bigcup_{k \ge 3}\cE_{M,k}$ defined above Lemma~\ref{lem:small versus large}.  
Starting with step~$j=T$, we now consider the sequence of random variables
\[
W(j) = 4X(i'_j) - m(i'_j), 
\]
which we stop when we reach a step $j \ge T$ such that $X(i'_j) \le M$ or the event $\cE_{M,i'_j}$ holds. 
At this point we claim that 
\begin{equation}\label{eq:inner:tree:increasing}
U_{k+1} \not\in I_k, \ X(k) > M \text{ and } \overline{\cE_{M,k}} 
\qquad \text{ imply } \qquad 
X(k+1) > M \text{ and } \overline{\cE_{M,k+1}}, 
\end{equation}
which means that the stopping condition cannot change from false to true when the chosen vertex~$U_{k+1}$ is not part of the inner tree. 
To establish~\eqref{eq:inner:tree:increasing}, suppose that $U_{k+1} \not\in I_k$. Then $U_{k+1}$ is a leaf, and its neighbor $w=W_{k+1}$ is in $I_k$. Consequently
\begin{equation}\label{eq:free}
U_{k+1} \not\in I_k 
\qquad \text{ implies } \qquad 
I_{k+1}=I_k, \ X(k+1)=X(k) \text{ and }  m(k+1)=m(k).
\end{equation}
Furthermore, using $d_{T_{k}}(v) \ge L_{k}(v)$, for every $v \in I_k$ we see that
\begin{equation}\label{eq:ratio}
U_{k+1} \not\in I_k 
\qquad \text{ implies } \qquad 
\frac{L_{k+1}(v)}{d_{T_{k+1}}(v)} = \frac{L_{k}(v)+\indic{v=w}}{d_{T_{k}}(v)+\indic{v=w}} \ge \frac{L_{k}(v)}{d_{T_{k}}(v)},
\end{equation}
Hence $S(k+1) \subseteq S(k)$, where~$S(k)$
is defined above Lemma~\ref{lem:small versus large}. 
Using~$X(k+1) \ge X(k)$, this establishes~\eqref{eq:inner:tree:increasing} by definition of~$\cE_{M,k}$.

We now turn to the expected changes of $W(j)$. 
Before stopping, we have 
\[
\Delta W = W(j+1) - W(j) = \begin{cases}
    4 & \text{if } W_{i'_{j+1}} \text{ is a leaf in } T_{i'_{j+1}-1}, \\
    -1 & \text{if } W_{i'_{j+1}} \text{ lies in }  I_{i'_{j+1}-1}.
\end{cases}
\]
Before stopping, using~\eqref{eq:free}--\eqref{eq:ratio} it follows that 
\begin{equation}\label{eq:lower:E:W:change} 
\begin{split}
\EE[ \Delta W \mid \cG'_{j}, \: i'_{j+1}=k+1] & = \EE\Biggsqpar{ \sum_{ v \in I_{k}}  \frac{1}{X(k)}\Biggpar{4  \frac{ L_{k}(v)}{ d_{ T_{k}}(v)} - \frac{ d_{ T_{k}}(v) - L_{k}(v)}{ d_{ T_{k}}(v)}}  \: \Biggl| \: \cG'_{j}, \: i'_{j+1}=k+1}\\
& = \frac{1}{X(i'_j)}  \cdot  \sum_{ v\in I_{i'_j}}  \EE\Biggsqpar{ 5 \frac{ L_{k}(v)}{ d_{ T_{k}}(v)} - 1  \: \Biggl| \:\cG'_{j}, \: i'_{j+1}=k+1}\\
& \ge \frac{1}{X(i'_j)}  \cdot \sum_{ v \in I_{i'_j}}  \Biggpar{5 \frac{ L_{i'_j}(v)}{ d_{ T_{i'_j}}(v)} - 1}\\
& \ge \frac{1}{X(i'_j)}  \cdot \Bigpar{\tfrac{5}{2} \bigpar{X(i'_j) - |S(i'_j)|}-X(i'_j)}. 
\end{split}
\end{equation}
where $S(i'_j)$ contains all $v \in I_{i'_j}$ with $L_{i'_j}(v) < d_{T_{i'_j}}(v)/2$. 
Before stopping we have $X(i'_j) > M$ and $\overline{\cE_{M,i'_j}}$ holds, which implies $|S(i'_j)| \le \tfrac{3}{5} X(i'_j)$. 
Since the lower bound in~\eqref{eq:lower:E:W:change} is $\cG'_{j}$-measurable and does not depend on the value of~$i'_{j+1}$, by averaging over $i'_{j+1}$ we obtain that 
\begin{align*} 
X(i'_j) \cdot \EE[ \Delta W \mid \cG'_{j}]  \ge \tfrac{3}{2} \cdot X(i'_j) - \tfrac{5}{2}\cdot |S(i'_j)| \ge 0 .
\end{align*}
After stopping, the increments are zero. 
Thus the stopped sequence $(W(j))_{j \ge T}$ is a submartingale with respect to $(\cG'_j)_{j \ge T}$. For $j \ge T$, its one-step changes satisfy 
\[  
\bigl|W(j+1) - W(j)\bigr| \le 4.
\]
Using~\eqref{eq:j:identity}, the initial value $W(T)$ satisfies
\[
W(T) = 4X(i'_T) - m(i'_T) = 5X(i'_T)-T-1 \ge 4-T \ge -T .
\]
For every $j \ge J$, using $T \le J/12 \le j/12$ we see that ${W(j) < -j/6}$ implies ${W(j)-W(T)} < {-j/6+T} \le -j/12$. 
A variant of Azuma-Hoeffding for submartingales (see, e.g.,~\cite[Remark~10]{W2016TBD}) therefore yields 
\[ \Pr\bigl( W(j) < -j/6 \bigr) \le \Pr\bigl( W(j)-W(T) < -j/12 \bigr) \le \exp\left\{ - \frac{\Omega(j^{2})}{(j-T)4^2}\right\} \le e^{ -\Omega(j)}.
\]
Hence a union bound over all $j \ge J$ yields
\begin{equation}\label{eq:W:chernoff:unionbound}
\Pr\bigl(\exists j \ge J \text{ s.t.\ } W(j) < -j/6 \bigr) \le \sum_{j \ge J}e^{ -\Omega(j)} \le e^{-\Omega(J)}. 
\end{equation}

We now transfer estimate~\eqref{eq:W:chernoff:unionbound} to ordinary time. 
Suppose that $X(i'_T)>M$ and $\overline{\cE_M}$ hold. By monotonicity of $X(n)$ and the definition of $\cE_{M}=\bigcup_{k\ge 3}\cE_{M,k}$, the sequence $W$ never stops. 
Supposing $n\in [i'_j, i'_{j+1})$ we have $t'(n)=j$, so~\eqref{eq:j:identity} gives
\begin{equation}\label{eq:j:identity:othertime}
t'(n) = X(n)+m(n)-1.
\end{equation}
Whenever $m(n) > 5 X(n)$ equation~\eqref{eq:j:identity:othertime} implies $m(n) \ge (5/6)t'(n)+5/6$ and thus  
\[W(t'(n)) = 4 X(n) -m(n) \leq -m(n)/5 \leq -t'(n)/6.\]
Noting that $t'(N) \ge J$ implies $t'(n) \ge J$ for all $n \ge N$, it follows that 
\begin{equation}\label{eq:m:bound}
\begin{split}
\Pr( \exists n \ge N \text{ such that } m(n) > 5 X(n) ) & \le \Pr(t'(N) < J) + \Pr(X(i'_{T}) \le M) + \Pr(\cE_M)\\
& \qquad + \Pr\bigl(\exists j \ge J \text{ s.t.\ } W(j) < -j/6 \bigr).
\end{split}
\end{equation}
As $N \to \infty$, the last two probabilities in~\eqref{eq:m:bound} tend to $0$ by Lemma~\ref{lem:small versus large} and~\eqref{eq:W:chernoff:unionbound}. 
Using~\eqref{eq:j:identity:othertime} we have $t'(N) \ge X(N)-1$, 
and since (trivially) $i'_j \ge j$, we have $X(i'_T) \ge X(T)$.
Since $J \le \log N$ and $M \le \log(T)$ 
by Lemma~\ref{lem:t:X:lower} the first two probabilities on the r.h.s.\ also tend to $0$, completing the proof of Lemma~\ref{lem:m versus X}. 
\end{proof}

Next we observe that Lemma~\ref{lem:m versus X} implies that typically $ X(k) = \Omega( t(k))$, where $t(k)$ is the largest $j$ such that $i_j \le k$. To see this, let $\ell(n)$ be the number of steps  $k$ up to step $n$ in which~$U_k$ is a leaf attached to a vertex in $ X_{1,1}$, and observe
\[ j = X(i_j) + m(i_j) + \ell(i_j) -1,\]
as $U_k \in Z(k-1)$ implies that step $k$ is an internal step,
adds a new vertex to the inner tree, or is a step in which a leaf attached to a $ X_{1,1}$ vertex is replicated. Next observe that $ \ell(i_j) \le X(i_j)$ as a vertex in the
inner tree can play the role of the vertex $W_k$ on a step in which $U_k$ is a leaf attached to a vertex in $  X_{1,1}$ at most once. So, if $ m(i_j) \le 5 X(i_j)$ then we have $ j \le 7X(i_j)$.
This observation, together with Lemma~\ref{lem:m versus X} establishes the following.
\begin{cl}\label{cl:X versus t}
We have 
\[ \lim_{N \to \infty} \Pr( \exists n \ge N \text{ such that } t(n) > 7 X(n) ) = 0.\]
\end{cl}

The variable $X_{1,1}$ plays a special role in our argument, and we will see below
that it will be useful to consider the variable $ X'(k) = X(k) - X_{1,1}(k)$. We will
need to bound $ X'(n)$ relative to $t(n)$. We achieve such a bound by bounding $ X_{1,1}(k)$ relative to $ X(k)$. 
\begin{lem}\label{lem:X11 versus X}
We have 
\[ \lim_{N \to \infty} \Pr(\exists n \ge N \text{ such that } X_{1,1}(n) > 0.4 X(n)) = 0.\]
\end{lem}
\begin{proof}
Let $T=\log N$. 
We verify that $ X $ has a lower barrier at $ \eta X_{1,1}$, where $ \eta = ( 3 + \sqrt{7})/2 \approx 2.82$. 
For this purpose, we define  
\[
Y(k) = X(k) - \eta X_{1,1}(k).
\]
Note that $X$ and $X_{1,1}$ are both determined by the extended inner tree.  
(Indeed, if $U_{k+1}\not\in Z(k)$, then $U_{k+1}$ is a leaf whose neighbor $W_{k+1}$ lies in $I_k\setminus X_{1,1}(k)$. The new vertex is attached to~$W_{k+1}$, so the inner tree is unchanged. Moreover, $W_{k+1}$ already has a leaf neighbor and acquires another, so it neither enters nor leaves $X_{1,1}$.)  
To verify the lower-barrier condition, suppose that~$Y(k)<0$ and $U_{k+1} \in Z(k)$. 
If $ U_{k+1} \in  X(k)  \setminus X_{1,1}(k)$ then the minimum change in $Y$ is $ 1 -\eta$, which results if $W_{k+1}$ is a leaf. If $ U_{k+1}$ is in $X_{1,1}$ then there is a probability $1/2$ that a new vertex enters $X$ while $ X_{1,1}$ remains unchanged and this results in~$Y$ increasing by~1 (in the other case a leaf is added to its inner tree neighbor, and $Y$ does not change; here we assume that no two vertices in $X_{1,1}(k)$ are adjacent, which holds whenever $k > 4$). 
Finally if~$ U_{k+1}$ is a leaf attached to a vertex in $ X_{1,1}(k)$ then $X_{1,1}$ decreases by 1 and the change in $Y$ is~$\eta$. Putting these observations together, on $ X < \eta X_{1,1}$ (which implies $X(1-\eta) > (1-\eta)\eta X_{1,1}$ due to $\eta>1$) we have
\begin{align*} 
| Z(k) | \cdot \EE[ Y(k+1) - Y(k) \mid \cF_k, \: U_{k+1} \in Z(k)] 
& \ge ( X- X_{1,1}) (1 - \eta) + \frac{ X_{1,1}}{2} + \eta X_{1,1} \\
& = X( 1 -\eta) + X_{1,1}\left( 2\eta - \frac12 \right) \\
& > X_{1,1} \cdot \left(- \eta^2 + 3 \eta - \frac12  \right) = 0.
\end{align*}
Moreover, $|\Delta X| \le 1$, $|\Delta X_{1,1}|\le2$, and $X(3)=1$, $X_{1,1}(3)=0$, so the boundedness assumptions of Lemma~\ref{lem:barrier} hold.
Recalling $T=\log N$, by applying Lemma~\ref{lem:barrier} we infer for all sufficiently large~$N$ that
\begin{equation}\label{eq:lem:barrier:2:lower}
\begin{split}
\Pr \Biggl(\exists t \ge T \text{ s.t.\ }  X(i_t) < \eta X_{1,1}(i_t) - t^{3/4}\Biggr) \le e^{-\Omega(\sqrt{\log N})}.
\end{split}
\end{equation}

We now transfer estimate~\eqref{eq:lem:barrier:2:lower} to ordinary time.
Since $0.4\eta-1 \ge 0.12$, whenever $X_{1,1}(n) > 0.4 X(n)$, $X(n) \ge t(n)/7$ and $t(n)$ is sufficiently large, it follows that 
\[
Y(n) < -(0.4\eta-1) X(n) \le -(0.4\eta-1) t(n)/7 < -t(n)^{3/4} .
\]
Since $X$ and $X_{1,1}$ are determined by the extended inner tree, we have $Y(n) = Y(i_{t(n)})$. 
Using monotonicity of $t(n)$, it follows that 
\begin{equation}\label{eq:transfer:1:upper}
\begin{split}
& \Pr\bigl(\exists n\ge N \text{ s.t.\ } X_{1,1}(n)>0.4 X(n) \bigr)\\
& \qquad \le \Pr\bigl(t(N) < T\bigr) + \Pr(\exists n\ge T \text{ s.t.\ } t(n) > 7X(n)\bigr)\\
& \qquad \qquad + \Pr\Bigl(\exists t\ge T \text{ s.t.\ } X(i_{t}) <  \eta X_{1,1}(i_t)-t^{3/4}\Bigr) .
\end{split}
\end{equation}
Recalling $T=\log N$, as $N \to \infty$,  the last three probabilities in~\eqref{eq:transfer:1:upper} tend to~$0$ by Lemma~\ref{lem:t:X:lower}, Claim~\ref{cl:X versus t} and~\eqref{eq:lem:barrier:2:lower}, completing the proof of Lemma~\ref{lem:X11 versus X}. 
\end{proof}
We close this section by noting that Lemma~\ref{lem:X11 versus X} implies for $ X'(k) = X(k) - X_{1,1}(k)$ that
\begin{equation} \label{eq:X' versus X}
\lim_{N \to \infty} \Pr( \exists n \ge N \text{ such that } X'(n) < X(n)/2) = 0.
\end{equation}

\section{Diameter}\label{sec:Diameter}
In this section we prove the diameter result Theorem~\ref{theory:diameter}, without relying\footnote{To clarify: to avoid circular reasoning, it is important that the results in Section~\ref{sec:Diameter} are independent of those in the earlier Section~\ref{sec:pre}, since some of the proofs there already used, via  Lemma~\ref{lem:t:X:lower}, the diameter bounds established here.} on the results from Section~\ref{sec:pre}.  
To this end it suffices (cf.~Lemma~\ref{lem:as}) to prove, setting $ \eps(n)=(\log n)^{-1/3}$, that
\begin{equation}\label{eq:theory:diameter:pr}
\lim_{N \to \infty} \Pr\Bigl( \exists n \ge N \text{ such that } {\rm diam}(T_n)/\log n \not\in [\tfrac{4}{3}-\eps(n), 2e+\eps(n)]\Bigr) = 0 .
\end{equation}

\subsection{Upper bound: coupling with random recursive tree}\label{sec:coupling}
We prove an upper bound on the diameter, by carefully coupling the inner tree with a subtree of the uniform random recursive tree $R_n$. 
\begin{lem}[Subtree coupling]\label{lem:coupling} For $n \ge 3$
    there is a coupling between $T_n$ and $R_n$ such that there exists a bijection $\phi_n : V(T_n) \rightarrow V(R_n)$ 
whose restriction to~$V(I_n)$ is an isomorphism from~$I_n$ onto a subtree of~$R_n$.
\end{lem}
\begin{proof} 
We define the coupling and bijection $\phi_n$ inductively.
Since $T_3$ and $R_3$ have the same distribution, 
using a trivial coupling we can take $ \phi_3$ to be the identity map.

 Suppose that we have $T_{n-1}$, $R_{n-1}$, and a bijection $\phi_{n-1}: V(T_{n-1})\rightarrow V(R_{n-1})$ 
 whose restriction to~$V(I_{n-1})$ is an isomorphism from~$I_{n-1}$ onto a subtree of~$R_{n-1}$.
 The tree $T_n$ is obtained from $T_{n-1}$ by choosing a uniform random $u \in V(T_{n-1})$ and attaching a leaf $t$ to a random neighbor $w$ of $u$. We obtain $R_n$ from $R_{n-1}$ by attaching a leaf $r$ to $\phi_{n-1}(u)$. Since $\phi_{n-1}(u)$ is a uniform random choice from $V(R_{n-1})$, we find that $R_n$ has the correct distribution. 

Our definition of $\phi_n$ given $\phi_{n-1}$ is based on whether or not $w$ is a leaf in $T_{n-1}$. 
If $w$ is not a leaf, then we simply extend $\phi_{n-1}$ to $\phi_n$ by defining $\phi_n(t) = r$ and $\phi_n(z) = \phi_{n-1}(z)$ for $z \in V(T_{n-1})$. If $w$ is a leaf, then we set $\phi_n(w) = r$, $\phi_n(t) = \phi_{n-1}(w)$, and $\phi_n(z) = \phi_{n-1}(z)$ on $V(T_n)\setminus\{w,t\}$. 

It remains to check that $\phi_n$  restricted to~$V(I_{n})$ is an isomorphism onto a subtree of~$R_{n}$.
If $w$ is not a leaf, then $I_n = I_{n-1}$ and $\phi_n$ agrees with $\phi_{n-1}$ on $V(I_n)$, so the claim follows from our inductive hypothesis. 
If $w$ is a leaf, then its unique neighbor $u$ belongs to $V(I_{n-1})$. In this case $I_n$ is obtained from $I_{n-1}$ by adding $w$ and the edge $uw$. The map $\phi_n$ agrees with $\phi_{n-1}$ on $V(I_{n-1})$ and maps $uw$ to the newly added edge $\phi_{n-1}(u)r$ of $R_n$, proving the claim.
\end{proof}

Since~$I_n$ is a subtree of~$R_n$, under the coupling of Lemma~\ref{lem:coupling} we have 
\begin{equation}\label{eq:diam:coupling}
{\rm diam} (T_n) \leq {2+ {\rm diam}(R_n)} \le {2 \: +\: 2 \cdot H_n},
\end{equation}
where $H_n$ denotes the height of the random recursive tree~$R_n$.
Addario-Berry and Ford \cite[Corollary 1.3]{AF} showed that there are constants $a,A>0$ such that, for $x \ge 0$, we have 
\begin{equation}\label{eq:diam:coupling:Pr}
\Pr(H_n \ge \EE H_n + x) \le A e^{-a x}
\quad \text{ and }\quad 
\EE H_n = e \log n - \Theta(\log \log n) .
\end{equation}
Combining~\eqref{eq:diam:coupling} and~\eqref{eq:diam:coupling:Pr} establishes the following upper tail estimate on the diameter of~$T_n$. 
\begin{lem}\label{lem:diameter:pr:uppertail}
For $\eps>0$, whenever $\eps \log n$ and $n$ are sufficiently large, we have
\begin{equation}\label{eq:lem:diameter:pr:uppertail}
 \Pr\bigl({\rm diam}(T_n) \ge 2e \log n + \tfrac{1}{2}\eps \log n\bigr) \le e^{-\Omega(\eps \log n)}.
\end{equation}
\end{lem}

\subsection{Lower bound}\label{sec:diamlower}
We prove a lower bound on the diameter, by exploring long paths via a simple token process.
\begin{lem} \label{cl:diamlower}
For $\eps \in (0,1]$, whenever $\eps^2 \log n$ and $n$ are sufficiently large, we have 
\begin{equation}\label{eq:lem:diameter:pr:lowertail}
 \Pr\bigl({\rm diam}(T_n) \le \tfrac{4}{3} \log n - \tfrac{1}{2}\eps \log n\bigr) \le e^{-\Omega(\eps^2 \log n)}.
\end{equation}
\end{lem}
\begin{proof}
Put $T=\floor{n^{\eps/16}}$ and $M = \bigl\lceil{\bigpar{\tfrac{2}{3}-\tfrac{\eps}{4}} \log n}\bigr\rceil$.
Let $i_0$ be the first step after which the inner tree has two vertices, and denote these two adjacent vertices by $u$ and $u'$, respectively. 
The star-estimates from the introduction give $\Pr(i_0 > k) =2/(k-1)$ and thus 
\begin{equation}\label{eq:i_0}
\Pr(i_0 > T) \le e^{-\Omega(\eps \log n)}, 
\end{equation}
which implies that the adjacent vertices $u$ and $u'$ exist with probability~$1$
We view the pair $uu'$ as the root of the tree.

Consider the following auxiliary token process, 
which initially places a token at~$u$ in step~$i_0$ (i.e., when the pair $u,u'$ is identified), 
and the token begins a process of moving away from the root as the tree grows. 
To define the motion of the token, suppose the token is at some vertex $v$. The token remains at $v$ until there is a step $k$ in which $U_k = v$ and $W_k = x$ such that $x \in L_{k-1}(v)$. In this event a new vertex is attached to $x$, and we move the token from $v$ to $x$.
Let the random variable $ D(n)$ be the total number of times the token is moved in the formation of $ T_n$, noting that the path taken by the token corresponds to a path in~$T_n$.  
Let $D'(n)$ be defined in the same way with $u'$ in the place of $u$ (i.e., where the initial token is at $u'$). 
These paths are vertex-disjoint in the tree~$T_n$ (since they lie on opposite sides of the edge $uu'$), so 
\begin{equation}\label{eq:lower:DnDn}
{\rm diam}(T_n) \ge D(n) + D'(n). 
\end{equation}

We henceforth focus on a lower bound for $D(n)$, since the same estimates hold for $D'(n)$. 
We introduce two additional auxiliary random variables, starting with 
\[
Y(n) = \sum_{i_0 < k \le n}Y_k 
\quad \text{ where } \quad
Y_k = \indic{\text{$U_k$ is the vertex holding the token in $T_{k-1}$}}.
\]
On $i_0 < k$, the conditional probability is always $\Pr(Y_k=1 \mid \cF_{k-1}) = 1/(k-1)$.
Hence, conditional on $\cF_{i_0}$, the random variable $Y(n)$ stochastically dominates a sum of independent Bernoulli variables with success probabilities $1/(k-1)$ for $i_0 < k \le n$. 
Furthermore, on $i_0 \le T = \lfloor n^{\eps/16} \rfloor$, the conditional mean of $Y(n)$ satisfies 
\[
\log n+1 \ge \EE[Y(n) | \cF_{i_0}] = \sum_{i_0 < k \le n}\frac{1}{k-1} \ge \int_{i_0}^{n} \frac{dx}{x} = \log(n/i_0) \ge \bigpar{1-\tfrac{\eps}{16}}\log n .
\]
Using stochastic domination, standard Chernoff bound arguments therefore give 
\begin{equation}\label{eq:Y0:Pr}
\Pr\bigpar{Y(n) < \bigpar{1-\tfrac{\eps}{8}}\log n \text{ and $i_0 \le T$}} \le e^{-\Omega(\eps^2 \log n)}.
\end{equation}

The second random variable is defined as follows.
We adopt the convention that
the zeroth move of the token is the original placement of the token on vertex $u$.
For $ i =1, 2, \dots $ let $ Z_i$ be the number of steps $k$, between moves $i-1$ and $i$ of the token (called episode~$i$ below), such that $U_k$ is the vertex with the token 
and $W_k$ is the non-leaf neighbor of the vertex with the token (called `static' steps below).
As each step $k$ in which $U_k$ is the vertex that holds the token results in incrementing either $D$ or one of the variables $ Z_i$, we have
\begin{equation}\label{def:Y}
Y(n) 
\le D(n) + \sum_{1 \le i \le D(n)+1} Z_i ,
\end{equation}
where we have an upper bound since ${Z_{{D(n)+1}}}$ counts all `static' steps in episode ${D(n)+1}$, 
whereas only those occurring by time $n$ contribute to $Y(n)$.

Now, the random variable $ Z_i$ is influenced by the number of leaf neighbors of the
vertex holding the token, which can increase while the token is at the vertex in two ways (i) when leaves of the vertex holding the token are chosen as $U_k$ and (ii) when the non-leaf neighbor of the vertex holding the token is $U_k$ and $W_k$ is the vertex holding the token. We take 
the impact of the first dynamic into account while ignoring the second. In particular, we claim 
that, conditional on the entire history up to the step corresponding to move $i-1$, the random variable $ Z_i$ is stochastically dominated by the random variable $R$ defined as follows. Consider an auxiliary Markov chain on $ \{0,1,2, \dots \}$ that starts at state $1$, has $0$ as an absorbing state, and has transition probabilities
\[ p_{\ell,0} = \frac{\ell}{ (\ell+1)^2}, \ \ \ p_{\ell,\ell} = \frac{1}{(\ell+1)^2}, \ \ \ p_{\ell,\ell+1} = \frac{\ell}{ \ell+1}.  \]
Let the random variable $R$ be the number of times the chain repeats any state before reaching the absorbing state. Note that if the chain reaches state $j$,
the probability that this chain transitions from state $j$ to the absorbing state before reaching state $j + 1$
is $ 1/(j+2) $ and so the probability that the chain ever reaches state $\ell \ge 2$ is
\[ \prod_{j=1}^{\ell-1} \frac{j+1}{ j+2} = \frac{2}{i+1}.   \]
Furthermore, if the chain reaches state $\ell$, then the number of steps until the chain exits this state is a geometric random variable, and the expected number of repeats at this state is
\[ \frac{ 1/ (\ell+1)^2}{ 1 - 1/(\ell+1)^2} = \frac{ 1}{ \ell(\ell+2)  }.\]
Putting everything together,  we have
\[ \EE[R] = \sum_{\ell=1}^\infty \frac{2}{ \ell(\ell+1) (\ell+2)} = \sum_{\ell=1}^\infty \biggpar{\frac{1}{\ell} - \frac{2}{\ell+1} + \frac{1}{\ell+2}} = \frac{1}{2}. \]
We claim that for each $i$, $Z=Z_i$ is stochastically dominated by $R$. 
To establish stochastic domination, we couple $R$ and $Z$ so that $Z \leq R$ as follows. Suppose the token is on vertex $v$, and
define the active leaves of $v$ to be a single leaf present when the token first reached $v$ 
together with the leaves added to $v$ during steps in which $U_k$ is an active leaf.
Let $A$ be the set of active leaves of $v$ together with $v$. In our coupling, we take a step of the auxiliary Markov chain 
or terminate the coupling only when $U_k \in A$. The coupling terminates exactly when the token moves. Assume that we have successfully defined the coupling so that the auxiliary chain is at state $\ell$ and $|A| = \ell+1$.  If $ U_k $ is a leaf in $A$ then an active leaf is added to the tree and the chain advances to state $\ell+1$. Note that, conditioned on $ U_k \in A$, the probability of this event is exactly the probability that the auxiliary chain moves to state $\ell+1$. If $U_k = v$ 
and $ W_k $ is a leaf then the token is moved off of vertex $v$ and we terminate the coupling. If $U_k = v$ and $W_k$ is the non-leaf neighbor of $v$ then the chain repeats in the same state (and the token does not move). Note that the probability of this event, conditioned on $ U_k = v$, is $ 1/d(v) \le 1/(\ell+1)$. So, we can set our coupling so that the Markov chain repeats in state $\ell$ whenever this event occurs. Therefore, $|A|$ is equal to the state of the chain plus one until termination, and $ Z_i \le R$, as claimed. 
Repeating this coupling sequentially shows that 
$\sum_{1 \le i \le r}Z_i$ is stochastically dominated by $\sum_{1 \le i \le r}R_i$, where the $R_i$ are independent copies of~$R$. 
Hence, for any $t>0$, 
\begin{equation}\label{eq:Z:stochastic:dom}
\Pr\bigpar{\sum_{1 \le i \le r}Z_i \ge r/2+t} \le \Pr\bigpar{\sum_{1 \le i \le r}R_i \ge r/2+t} .
\end{equation}

Note that, regardless of the state of the Markov chain, the probability of transitioning to the absorbing state 
is always at least the probability of repeating in the current state. So, if we condition on any history of the
chain the probability that we increment $R$ on the next step is at most the probability of absorption. It follows that
we have $ \Pr(R \ge k) \leq  (1/2)^k$, and using $R \ge 0$ it follows that for any $x \ge 0$ we have, say, 
\[
\Pr(|R-1/2| \ge x) 
\le 2 \cdot 2^{-x}.
\]
Using Bernstein's inequality for sums of mean-zero subexponential random variables (see Proposition~2.7.1 and Theorem~2.8.1 in~\cite{Vershynin2018}), in view of $\EE R=1/2$ we have
\begin{equation}\label{eq:Z:stochastic:dom:tail}
\Pr\bigpar{\sum_{1 \le i \le r}R_i \ge r/2+t} \le 2 \cdot \exp\Bigpar{ -\Omega\bigpar{\min\bigcpar{t, \: t^2/r}}} .
\end{equation}

We now convert these estimates into the desired tail-estimate for $D(n)$. If $D(n) \le M$ and $Y(n) \ge (1-\eps/8) \log n$, then using~\eqref{def:Y} we have, say,  
\[
\sum_{1 \le i \le M+1} Z_i \ge Y(n)-M \ge (M+1)/2 + \tfrac{\eps}{6} \cdot \log n. 
\]
By combining~\eqref{eq:i_0} and~\eqref{eq:Y0:Pr} with~\eqref{eq:Z:stochastic:dom:tail} and $M=\Theta(\log n)$, it therefore follows that 
\begin{equation}\label{eq:tail:Dn}
\begin{split}
 \Pr\bigl(D(n) \le M \bigr) & \le \Pr(i_0 > n^{\eps/16}) \\
 & \qquad + \Pr\bigpar{Y(n) < \bigpar{1-\tfrac{\eps}{8}}\log n \text{ and $i_0 \le n^{\eps/16}$}}\\
 & \qquad + \Pr\bigpar{\sum_{1 \le i \le M+1} Z_i \ge (M+1)/2 + \tfrac{\eps}{6} \cdot \log n}\\
 & \le e^{-\Omega(\eps^2 \log n)}.
\end{split}
\end{equation}
Note that $D(n) > M$ and $D'(n) > M$ together imply ${\rm diam}(T_n) > 2M \ge \tfrac{4}{3} \log n - \tfrac{1}{2}\eps \log n$.  
Since the same estimate~\eqref{eq:tail:Dn} also applies to $D'(n)$, 
the desired tail inequality~\eqref{eq:lem:diameter:pr:lowertail} therefore follows by a union bound argument, completing the proof of Lemma~\ref{cl:diamlower}. 
\end{proof}

\subsection{Union bound over sequences of steps}
We now prove the diameter estimate~\eqref{eq:theory:diameter:pr}, where $\eps(n) = (\log n)^{-1/3}$. 
Inspired by~\cite{RWBSR}, we use a careful union bound argument over the sequence of steps~$n_j = \ceil{e^{j^2}}$, exploiting that the diameter is nearly unchanged between two such steps.
Indeed, let $N$ be sufficiently large and $J=\floor{\sqrt{\log N}}$, and for $j \ge J$ let $\cD_j$ denote the event~that 
\[
\frac{{\rm diam}(T_{n_j})}{\log n_j} \in \Bigsqpar{\frac{4}{3}-\eps(n_j)/2, \: 2e + \eps(n_j)/2}.
\]
For $n_j \le n \le n_{j+1}$ and $j \ge J$, we have 
\[
\eps(n) = (1+o(1))j^{-2/3} \quad \text{ and } \quad 
\frac{\log n_{j+1}}{\log n_{j}} = 1 + O\bigpar{j^{-1}} .
\]
Since the diameter is non-decreasing (when a new leaf is added), on $\cD_{j} \cap \cD_{j+1}$ we have 
\[
\frac{{\rm diam}(T_n)}{\log n} \ge \frac{{\rm diam}(T_{n_j})}{\log n_j} \cdot \frac{\log n_j}{\log n} \ge \frac{4}{3} - \frac{\eps(n_j)}{2} - O\bigpar{j^{-1}}  ,
\]
as well as 
\[
\frac{{\rm diam}(T_n)}{\log n} \le \frac{{\rm diam}(T_{n_{j+1}})}{\log n_{j+1}} \cdot \frac{\log n_{j+1}}{\log n}  \le 2e + \frac{\eps(n_{j+1})}{2} + O\bigpar{j^{-1}} . 
\]
Since $j^{-1}= o(\eps(n))$, for $j \ge J$ large enough it therefore follows that 
\[
\frac{{\rm diam}(T_n)}{\log n} \in \Bigsqpar{\frac{4}{3}-\eps(n), \: 2e + \eps(n)}.
\]
Since $n_J \le N$ and $\eps(n_j) = (\log n_j)^{-1/3}$, 
using Lemmas~\ref{lem:diameter:pr:uppertail} and~\ref{cl:diamlower} it follows that 
\begin{equation*}
\begin{split}
& \Pr\Bigl( \exists n \ge N \text{ such that } {\rm diam}(T_n)/\log n \not\in [\tfrac{4}{3}-\eps(n), 2e+\eps(n)]\Bigr)\\
& \qquad \le \Pr\Bigl( \exists j \ge J \text{ such that } \overline{\cD_j}\Bigr)\\
& \qquad \le \sum_{j \ge J}e^{-\Omega\bigpar{\eps^2(n_j) \log(n_j)}} \le e^{-\Omega(J^{2/3})}, 
\end{split}
\end{equation*}
which tends to $0$ as $N \to \infty$, completing the proof of~\eqref{eq:theory:diameter:pr} and thus Theorem~\ref{theory:diameter}.

\section{Large degree vertices}\label{sec:LargeDegree}
In this section we prove the degree tail bound \Cref{lem:large}. 
To this end it suffices (cf.~Lemma~\ref{lem:as}) to prove, for $d$ sufficiently large and fixed, that 
\beq{eq:Xkbound:Pr} 
\lim_{N \to \infty} \Pr\left( \exists n \ge N \text{ such that } X_{\geq d}(n) \ge  X(n) \cdot 8/\sqrt{\log d} \right) = 0 .
\enq

With $X_{\geq d}(n) = |B_d(n)|$ in mind, let 
\[
B_d(n) = \{v: \: d_{T_n}(v) \geq d\}
\qquad \text{ and } \qquad 
G_d(n) = B_d(n)\setminus (F_d(n) \cup H_d(n)) ,
\]
where, defining $M_v(n) = \{k\leq n: W_k = v, \;k \text{ an internal step}\}$, we set 
\[
F_d(n) = \{v: \: |M_v(n)| \geq \sqrt{\log d}\}
\qquad \text{ and } \qquad 
H_d(n) = \{v: \: d_{I_n}(v) \geq \sqrt{\log d}\}. \]
So $ F_d(n)$ contains the vertices in $I_n$ that have many neighbors that were
generated in
internal steps; $ H_d(n)$ contains the vertices that have large degree in
the inner tree; and $ G_d(n)$ contains the large degree vertices that are in
neither $ F_d(n)$ nor $ H_d(n)$. We show that all three sets are small. The fact that $ G_d(n)$ is small 
follows from an application of individualized randomness which shows that it is unlikely for 
the external steps to generate a large number of leaves at $v$ without also accumulating 
some number of inner tree neighbors of $v$.

First, note that deterministically
\begin{equation}\label{eq:Hd:bound}
|H_d(n)| < 2X(n)/\sqrt{\log d},
\end{equation}
because the sum over $ v \in I_n$ of the degree of $v$ in $I_n$ is $2|I_n| - 2 = 2X(n) - 2$.

To bound $|F_d(n)|$, note that $\sqrt{\log d} \, |F_d(n)| \le \sum_v |M_v(n)| =m(n)$, where $ m(n)$ denotes the number of internal steps up to step $n$.
Using Lemma~\ref{lem:m versus X} we therefore have 
\begin{equation}\label{eq:Fd:bound}
\begin{split}
& \lim_{N \to \infty} \Pr\bigl(\exists n \ge N \text{ such that } |F_d(n)| > 5X(n)/\sqrt{\log d}\bigr) \\
& \qquad \le \lim_{N \to \infty} \Pr\bigl( \exists n \ge N \text{ such that } m(n) > 5 X(n)\bigr) = 0 . 
\end{split}
\end{equation}

It remains to bound $|G_d(n)|$. Here we apply individualized randomness, 
as defined in \Cref{sec:ind}. Fix $v \in G_d(n)$. 
Recall that \emph{conditioned on a given step being external with location $v$}, the probability that $v$ receives a new leaf is $a/(a+1)$, where $a$ is $v$'s current degree, and with probability $1/(a+1)$ a leaf of $v$ becomes a degree two vertex and thus joins $ I_n$, which we call a bad step. As $ v \in B_d(n) \setminus F_d(n)$, 
there are at least $d-2 \sqrt{\log d} > d/2$ external steps with location $v$ before time $n$ (since every vertex enters the inner tree
with degree~$2$).  
Furthermore, as $v \not \in H_d(n)$, at most $\sqrt{\log d}$ of the first $d/2$ external steps at $v$ are bad steps. Recall that the variables $ E_{v,i}$ defined in Section~\ref{sec:ind} govern the external steps at $v$. Let $I\in \binom{[d/2]}{\leq \sqrt{\log d}}$ be the set of indices of the bad steps among the first $d/2$ external steps at $v$. Now, as the degree of $v$ immediately before the $j^{\rm th}$ external step at $v$ is at least 
$(j+1)/2$, 
\beq{eq:cond1}\mbox{for all $ j \in I$ we have $E_{v,j} \geq 1 - 2/(j + 3)$}.\enq  
Conversely, the degree of $v$ immediately before the $j^{\rm th}$ 
external step at $v$ is at most $j + 2\sqrt{\log d}$ since $v \not \in (F_d(n) \cup H_d(n))$, so 
\beq{eq:cond2}
\mbox{for any $j \in [d/2] \setminus I$, we have $E_{v,j} < (j + 2\sqrt{\log d})/(j + 2\sqrt{\log d} + 1)$.}\enq

Let $G_d'(n) :=\{ v \in I_n: \cA_v\}$, 
where $\cA_v$ denotes the auxiliary event that  vertex $v$ satisfies \eqref{eq:cond1} and \eqref{eq:cond2} for some index set $I\in \binom{[d/2]}{\leq \sqrt{\log d}}$.
For each vertex $v$ we have
\[
\Pr(\cA_v) 
\le \sum_{I \in \binom{[d/2]}{\leq \sqrt{\log d}}} \prod_{i \in I} \frac{2}{i+3} \prod_{i \not\in I} \frac{i + 2\sqrt{\log d}}{i + 2\sqrt{\log d} + 1}.\]
The second product is maximized when $I$ is the first $\sqrt{\log d}$ integers, in which case it telescopes and evaluates to at most $(1 + 3\sqrt{\log d})/(d/2 + 2\sqrt{\log d} + 1) < 8\sqrt{\log d}/d$; so
\[
\Pr(\cA_v) 
< 8d^{-1}\sqrt{\log d}\sum_{I \in \binom{[d/2]}{\leq \sqrt{\log d}}} \prod_{i \in I}  \frac{2}{i+3} .\]
Also, 
\[\sum_{I \in \binom{[d/2]}{\leq \sqrt{\log d}}} \prod_{i \in I} \frac{2}{i+3} < 2^{\sqrt{ \log d}}\left(\sum_{i =1}^{d/2 + 3} i^{-1}\right)^{\sqrt{\log d}} < (2\log d)^{\sqrt{\log d}}.\]
We find that 
\begin{equation}\label{eq:prob:Av}
\Pr(\cA_v) 
< 8d^{-1}(2 \log d)^{\sqrt{\log d} + 1/2}< d^{-1/2},
\end{equation}
using our assumption that $d$ is sufficiently large.

We conclude by proceeding similarly to~\eqref{eq:EM:domination}. 
Given $M \in {\mathbb Z}^+$, we denote by~$\cB_M$ the event that there exists a step $k \ge 3$ such that $|G_d(k)| \ge  X(k)/\sqrt{\log d}$ and $X(k) \ge M$.  
Among the first~$r$ vertices that enter the inner tree, let $Y_r$ count the number of vertices $v$ among them for which the event~$\cA_v$ holds.
Hence $|G_d(k)| \le |G'_d(k)| = Y_{X(k)}$. 
Note that conditions~\eqref{eq:cond1} and~\eqref{eq:cond2} of~$\cA_v$ depend only on the first $d/2$ entries of the individualized randomness sequence $(E_{v,i})_{i\ge1}$. 
Using~\eqref{eq:prob:Av} it follows that $Y_r$ is stochastically dominated by $\mathrm{Bin}(r,q)$, where $q:=d^{-1/2}$ (when the $j$-th vertex~$w_j$ enters the inner tree, $(E_{w_j,\ell})_{\ell \geq 1}$ has not yet been inspected, so the conditional probability of $\cA_v$ is always at most~$q$).
Since~$d$ is a constant, for all sufficiently large~$M$ a routine union bound argument gives
\begin{equation}\label{eq:EM:domination:degree}
\begin{split}
\Pr( \cB_{M} ) & \le \sum_{n \ge M}\Pr(\exists k \ge 3 \text{ such that } Y_{X(k)}\ge X(k)/\sqrt{\log d} \text{ and } X(k) = n)\\
& \le \sum_{n \ge M}\Pr\bigl(\mathrm{Bin}(n,d^{-1/2}) \ge n/\sqrt{\log d}\bigr) \le \sum_{n \ge M}e^{-\Omega(n)} \le e^{-\Omega(M)}. 
\end{split}
\end{equation}
Since the number $X(n)$ of internal vertices is monotone increasing, by combining Lemma~\ref{lem:t:X:lower} with~\eqref{eq:EM:domination:degree} it follows~that 
\begin{equation}\label{eq:EM:domination:degree:2}
\begin{split}
& \lim_{N \to \infty} \Pr\bigl(\exists n \ge N \text{ such that } |G_d(n)| \ge  X(n)/\sqrt{\log d}\bigr) \\
& \qquad \le \lim_{N \to \infty} \Bigsqpar{\Pr(X(N) < \floor{\log N}) + \Pr(\cB_{\floor{\log N}})}= 0.
\end{split}
\end{equation}
Recalling that  $X_{\geq d}(n) \le {|G_d(n)| + |F_d(n)|+ |H_d(n)|}$, 
this completes, together with~\eqref{eq:Fd:bound} and the deterministic bound~\eqref{eq:Hd:bound}, the proof of equation~\eqref{eq:Xkbound:Pr} and thus Lemma~\ref{lem:large}.

\section{Size of the inner tree: lower bound}\label{sec:SizeInnerTree}
In this section we prove the lower bound of Theorem~\ref{theory:inner}, which concerns the number $X(n)$ of vertices in the inner tree~$I_n$. 
To this end it suffices (cf.~Lemma~\ref{lem:as}) to prove that
\begin{equation}\label{eq:theory:inner:Pr}
\lim_{N \to \infty} \Pr\left( \exists n \ge N \text{ such that } X(n) \le n^{0.43}\right) = 0 .
\end{equation}

Note that we get a new vertex
in the inner tree at step $k\ge 4$ if $ U_{k} \in I_{k-1}$ and $ W_{k}$ is a leaf. 
Recall that $ X_{i,j}(k)$ is the number of vertices in $I_k$ that have $i$ leaf neighbors and $j$ non-leaf neighbors. For $ k \ge 3$ we have 
\begin{equation}\label{eq:driftX}
\EE[ \Delta X \mid \cF_k] = \sum_{i,j} \frac{i}{i+j} \cdot \frac{X_{i,j}(k)}{k},
\end{equation}
where $ \Delta A = A(k+1) -A (k)$ for any random variable $A$. Recall further that we sometimes abuse notation by using $ X_{i,j}$ to denote both a set of vertices and the cardinality of that set.

The vertices in $ X_{1,1}$ play
an important role in our argument for the lower bound. 
To see this, for $k \ge 3$ we define 
\[ X'(k) = X(k) - X_{1,1}(k) \ \ \ \ \text{ and } \ \ \ \
 \rho = \rho(T_k) = \frac{1}{ X'(k)} \sum_{(i,j) \neq (1,1)} \frac{i}{i+j} X_{i,j}(k).\]
(To clarify: it may be the case that $ X'(4)=0$, but for all other $k \ge 3$ we have $X'(k) >0$; in the case $ X'(4) = 0$ we simply set $ \rho = 0$.) 
Using~\eqref{eq:driftX}, the point is that 
\begin{equation}
\label{eq:basic expectation}
 \EE[ \Delta X \mid \cF_k] = \frac12 \cdot \frac{X_{1,1}(k)}{k} + \rho(T_k) \cdot \frac{X'(k)}{k} .
 \end{equation}

\subsection{Linear programming based estimate}\label{sec:LP}
In this section we establish bounds on $ \rho$ and $ X_{1,1}$, starting with
$\rho$. 
To this end, with foresight, we first choose $\eps > 0$ small enough, and then $d$ large enough,  
so that 
\[ 0.42+  2\eps < 7 - 2\pi^2/3 
\quad \text{ and }\quad 20/\sqrt{\log d} < \eps .
\]
Using this~$d$ and the $\cL_{i,j,M}$ as defined above \Cref{lem:positional}, we then define the events
\[
\cD_{k}=\cD_{k}(d) = \biggcpar{X_{> d}(k) > \frac{ 20 X'(k)}{ \sqrt{ \log d}}} 
\quad \text{ and } \quad \hat\cL_M = \bigvee_{ (i,j): i+j \le d} \cL_{i,j,M}.
\]
Using linear programming, we now derive a sufficient condition for the event $\rho(T_k) > 0.42$. 
\begin{lem} \label{lem:lower rho} 
If $\overline{\cD_{k} \vee \hat\cL_M}$, $X'(k) > M^{4/3}$ and $M$ is sufficiently large,  
then $\rho(T_k) > 0.42$. 
\end{lem}
\begin{proof}
    The strategy is to use positional randomness to establish 
    constraints on the collection of variables $  \{ X_{i,j}(k)/ X'(k) : (i,j) \neq (1,1) \}$, 
and then appeal to linear programming to derive a lower bound on $ \rho$.

Turning to the details, we begin with a simple inequality that plays a key role in the proof below. We have
    \begin{align}
    \nonumber \left(\frac{i}{i+j} - \frac{i-1}{i+j}\right) + (i + j)\left(\frac{i}{i+j} - \frac{i+1}{i+j+1}\right) &= \frac{1}{i+j} - \frac{j}{i+j+1} \\
    &=\label{eq:quant} \frac{i + j + 1 - j(i+j)}{(i+j)(i+j+1)},
    \end{align}
    which is positive only if $j = 1$.

    Define
    $$\Omega = \left\{ (i,j) \in \ZZ_{\ge 0}\times \ZZ_{> 0} \mid 2 \le i+j \le d+1 
    \text{ and } (i,j) \neq (0, d+1) \right\}$$ 
    and
    \[ a_{i,j}(k) =\frac{ X_{i,j}(k)}{ X'(k)} \quad \text{ for } (i,j) \in \Omega \setminus \{ (1,1)\}.\]
    This collection gives an approximate statistical description of $ I_k $ without the actual graph structure. Our goal is to place constraints on this collection when $X'(k)$ is large.

    A vertex $v$ that joins $ I$ at step $k \ge 4$ has one leaf neighbor and one non-leaf neighbor and is thus counted by $ X_{1,1}(k)$. We say that such a vertex $v$ is at position $ (1,1)$ when it enters $ I$. (N.b. The sole vertex in $ I_3$ enters the inner tree
    at position $(2,0)$.
     As we restrict attention to $ X'(k)$ large, this single vertex that joins $I$ at position $(2,0)$ has a negligible impact, as we will see below.)
 		Each vertex that enters at position $ (1,1)$ then passes through some collection of positions in $ \Omega$ in order to reach its position in $ I_k$. When a leaf is added to $v$, it moves one position to the right in $ \Omega$. When $ U_i = v$ and $ W_i$ is a leaf attached to $v$ then one of the leaf neighbors of $ v$ joins $ I$ and the position of $v$ moves up one and left one. We define
    a {\bf path} in $\Omega$ to be a list of points $(1,1) = p_1,\dots, p_\ell$ from $\Omega$ such that $p_{i+1} - p_i$ is either $(1,0)$ or $(-1,1)$. We add the restriction that a path stops as soon as it reaches a position $ (i,j)$ such that $ i+j = d+1$. Of course, some vertices in $I_k$ may have degree greater than any fixed $d$; for these vertices we simply truncate the associated path as soon as it reaches a position $(i,j)$ such that $ i+j = d+1$.
    Let $\cP$ be the set of such paths in $\Omega$ of length at least 2 (so we exclude
    the trivial path $ (1,1)$), and for $P \in \cP$, let $X_P(k)$ 
    be the number of vertices in $ I_k$ that have traced exactly the path $P$ to reach their position at time $k$.
     For a given path $P= p_1,\dots, p_\ell$, we use $P \circ R$ for the path $p_1,\dots, p_\ell, p_\ell + (1,0)$ 
    and $P \circ L$ for the path $p_1,\dots, p_\ell, p_\ell + (-1,1)$.  Let $\cP_{i,j} = \{P \in \cP: P \ni (i,j)\}$, and let $\cP_{i,j,L} = \{P \in \cP: (i,j),(i-1,j+1) \in P\}$ and $\cP_{i,j,R} = \{P \in \cP: (i,j),(i+1,j) \in P\}$. Also define $\cA_{i,j} = \{P \in \cP: P \mbox{ ends at } (i,j)\}$. We further define 
    $a_P(k) = X_P(k)/X'(k)$. We establish constraints on $ \{ a_{i,j}: (i,j) \in \Omega  \}$ by establishing constraints on the collection 
    $ \{a_P: P \in \cP \}$ and applying the observation 
     \[ a_{i,j} = \sum_{P \in \cA_{i,j} } a_P + \frac{\eta_{i,j}}{X'} \qquad \text{ for } \qquad (i,j) \in \Omega \setminus \{(1,1)\},\]
where $ \eta_{i,j} \in \{0,1\}$ equals $1$ if the vertex in $I_3$ is contributing to $X_{i,j}$ at step $k$.
    Define
    \[ \Omega^\inte = \{ (i,j) \in \Omega: i >0 \text{ and } i +j  \le d \}.\]
    Note that the assumption that $\overline{\hat\cL_M}$ holds (recall \eqref{eq:posdef}) implies a bound on the number of paths that exit the position $(i,j)$ to the left 
    relative to the number of paths that exit position $(i,j)$ to the right. Indeed, we have
    \beq{eq:branch} \forall (i,j) \in \Omega^\inte \quad \quad (i+j) \sum_{P \in \cP_{i,j, L}} a_P \leq \sum_{P \in \cP_{i,j,R}} a_P + 2 X'(k)^{-1/4},\enq
    where we include the factor of 2 to account for the possible impact of the vertex in $ I_3$, i.e.\ to account for $\eta_{i,j}$.
    In light of these constraints, we define a linear program. Consider the linear program
    with variables $ \{a_P : P \in \cP\}$, constraints given by
\beq{eq:branchpure} (i+j) \sum_{P \in \cP_{i,j, L}} a_P \leq \sum_{P \in \cP_{i,j,R}} a_P \quad \quad \forall (i,j) \in \Omega^\inte\enq
and
\[ \sum_{P \in \cP} a_P \ge 1 \quad \text { and } \quad a_P \ge 0 \ \ \forall P \in \cP, \]
with objective to minimize $ \phi(a)$, where
\[ \phi(a) = \sum_{ (i,j) \in \Omega'} \frac{i}{i+j} \sum_{P \in \cA_{i,j}} a_P    \]
and $ \Omega' = \Omega \setminus \{ (1,1) \}$. 
\begin{cl}
    This linear program has value greater than $7 - 2\pi^2/3 \approx 0.42$.
\end{cl}
\begin{proof}[Proof of claim]
 For each path $ P \in \cP$, let $ (i_P,j_P)$ denote the final position in $P$.
    Define the total order $\prec$ on $\Omega$ by writing $(k,\ell) \prec (i, j)$ if $k + \ell < i + j$ or ($k + \ell = i + j$ and $\ell < j $). Note that the constraint at $ (i,j)$ does not involve paths
    $P$ such that $ (i_P,j_P) \prec (i,j)$.

    We claim that the minimum of the LP is attained by the following assignment. 
    For $i=1, \dots, d-1$ define 
    \[  P_i = (1,1), (2,1), \dots, (i,1),(i-1,2), \]
    and set $ P_{\rm final} = (1,1), (2,1) ,\dots, (d,1)$.
    Consider the assignment $ \hat{a} $ that sets
    \[ \hat{a}_{P_i} = \frac{1}{ \binom{i+2}{2}} \quad \quad \text { for } \ i =1, \dots, d-1, \]
    sets
    \[ \hat{a}_{P_{\rm final}} = 1 - \sum_{i=1}^{d-1} \hat{a}_{P_i}, \]
    and sets $ \hat{a}_P = 0$ for all other paths $P \in \cP$.

    To see that $ \hat{a}$ is the optimal assignment for the LP, 
    first assume for the sake of contradiction that there is a minimizing assignment $a$ and $P \not\in \{P_1, \dots, P_{d-1}, P_{\rm final} \}$ such that $ j_P >1$ 
    and $P$ is in the support of $a$. Let $P$ be a path with this property that maximizes $ (i_P, j_P)$ in the order $\prec$. For ease of notation, set $i=i_P$ and $j=j_P$. First observe that the last step in $P$ is a step to the right; that is, we can write $P = P^- \circ R $  for some path $P^-$. Indeed, if the last step in $P$ is a step to the left then $ (i+1, j-1) \in \Omega^\inte$, (noting that if $i + j = d+1$, our truncation guarantees that the last step in $P$ is to the right) and the constraint at this position would imply that there is some path $Q$ such that $ (i_P, j_P) \prec (i_Q,j_Q) $ is in the support of $a$. Next observe that there is no path $Q$ in the support of $a$ that passes through the points $ (i-2,j+1), (i-3, j+2) $, since if such a path is in the support of $a$ then the constraint at $ (i-2,j+1)$ would imply that there is a path $S$ in the support of $a$
    that includes the point $ (i-1, j+1)$. As $ (i,j) \prec (i-1,j+1)$ this is a contradiction. So the only paths in the support of $a$ that pass through the points
    $ (i-1,j), (i-2, j+1)$ terminate at $(i-2,j+1)$.  Now we consider the function $a'$ given by adjusting $a$ as follows: reduce $ a_P $ to zero, reduce $\sum_{Q \in \cA_{i-1,j}} a_{Q \circ L}$  by 
    \[ \min\left\{ \frac{a_P}{i+j-1},\sum_{Q \in \cA_{i-1,j} } a_{Q \circ L} \right\}, \] and increase $a_{P^-}$ as well as
    $ a_{Q}$ for each $ Q \in \cA_{i-1,j}$ so that $a_P + a_{P^-}$ and $ a_Q + a_{Q \circ L}$ are unchanged. (In other words, we move the weight on $a_P$ and paths $ a_{Q \circ L}$ such that $Q \in \cA_{i-1,j}$ onto the paths given by truncating the last step.) Note that this function $a'$ is feasible for the LP.
    Furthermore, \eqref{eq:quant} with the assumption $j >1$ and $ i + j \ge 3$ (the latter condition coming from the fact that $P$ ends with a step to the right) gives
    \begin{align*} \phi(a') &\le \phi(a) + a_P \left(\frac{i-1}{ i+j-1} - \frac{i}{ i+j}  \right) 
   + \frac{a_P}{ (i+j-1)} \left( \frac{i-1}{i+j-1} - \frac{i-2}{i+j-1}    \right) \\
   &= \phi(a) + \frac{a_P}{i + j -1}\left(i+ j-1)\left(\frac{i-1}{ i+j-1} - \frac{i}{ i+j}  \right) 
   + \left( \frac{i-1}{i+j-1} - \frac{i-2}{i+j-1}    \right)\right) < \phi(a).
    \end{align*}
This is a contradiction.

    It remains to consider $P$ in the support of $a$ such that $ j_P =1$ and $ i_P < d$. In this case we observe that \eqref{eq:quant} implies that the function given by reducing $a_P$ to zero while increasing $a_{P \circ R}$ by $a_P(i+ j)/(i + j+ 1)$ and $a_{P \circ L}$ by $a_P/(i + j+ 1)$ reduces the objective function.

    With the determination of the support of the minimizer complete, we now consider the values of $ a_{P_1}, \dots , a_{P_{d-1}}, a_{P_{\rm final}}$ that minimize $ \phi$. 
    Note that the coefficients of the
    objective are 
    increasing on this sequence, 
    so for each $i$, the optimum function places as much weight as possible on $a_{P_1}, \dots , a_{P_{i}}$. So, the optimum function $a$ saturates the constraints at $(i,j)$ such
    that $j =1$. Thus, the minimizing function $a$ satisfies $ a_{P_1} = 1/3$, and for $ i = 2, \dots, d-1$ we have
    \[ (i+1)a_{P_i} = 1 - \sum_{r=1}^i a_{P_r}, \ \ \ \text{ so }
    \ \ \ \ (i+2) a_{P_i} = 1- \sum_{r=1}^{i-1} a_{P_r}.
    \] 
    As
    \[ 1 - \sum_{z=1}^{i-1} \binom{z+2}{2}^{-1} = 1 - \sum_{z=1}^{i-1}\biggsqpar{ \frac{2}{ z+1} - \frac{2}{z+2}} = \frac{2}{i+1},\]
    the function $\hat{a}$ defined above satisfies this recurrence, and is therefore the minimizer. Finally, we note that we have
    \begin{align*} \phi( \hat{a}) & = \sum_{i=1}^{d-1} \frac{i-1}{i+1} \cdot \binom{i+2}{2}^{-1} + \frac{d}{d+1} \left[ 1- \sum_{i=1}^{d-1} \binom{i+2}{2}^{-1} \right] \\ & =\sum_{i=1}^{d-1} \frac{i-1}{i+1} \cdot \binom{i+2}{2}^{-1} + \frac{d}{d+1} \left[ \sum_{i\ge d} \binom{i+2}{2}^{-1} \right] \\& 
    > \sum_{i\ge 1} \frac{i-1}{i+1} \cdot \binom{i+2}{2}^{-1} \\ &= \sum_{i \geq 1} \frac{2(i-1)}{(i+1)^2(i+2)} \\
& = \sum_{i \geq 1} \biggpar{\frac{6}{i+1} - \frac{6}{i+2}} - \sum_{i \geq 1}\frac{4}{(i+1)^2} \\
    & = 3 + 4 - 4\sum_{i \geq 1} \frac{1}{i^2} =  7 - 2\pi^2/3,\end{align*}
    where the inequality follows from \eqref{eq:quant}; as in the last paragraph, we can repeatedly move weight from $P$ with $j_P=1$ to $P'$ with $j_{P'} = 2$ in a way that decreases the objective function $\phi$.
\end{proof}

    With this understanding of the idealized LP in hand, we now note that $ (a_P:P \in \cP)$ can be approximated by $ ( a'_P: P \in \cP) $ which 
    is feasible for the LP. 
    We begin by replacing $ a_P$ with $ a'_P = X' a_P/ (X'-1)$ for all $P \in \cP$. This accounts for the
    impact of the vertex in $I_3$ (which is not counted by any $a_P$) while giving a collection of variables that sum to at least~$1$.
    Consider the constraints $(i,j)$ in increasing order with respect to the order 
    $ \prec$. Suppose that when we consider the constraint at $(i,j)$ we have
    \[ (i+j) \sum_{P \in \cP_{i,j,L}} a'_P = \sum_{P \in \cP_{i,j,R}} a'_P + \eps_{i,j}\]
 such that $ \eps_{i,j} >0$.
    For $P \in \cP_{i,j,L}$ define $ \overline{P}$ to be the path that follows $P$ to position $(i,j)$ and then stops there. We adjust $a'$ by transferring the weight on 
    paths $ P \in \cP_{i,j,L}$ to $ \overline{P} $ until the constraint at $ (i,j)$ is
    satisfied, which requires transferring at most $\eps_{i,j}$ total weight. Note that this operation has no impact on constraints at positions $ (x,y)$ such that $ (x,y) \prec (i,j)$, and the impact on constraints at positions $ (x,y)$ such that $(i,j) \prec (x,y)$ is at most $\eps_{i,j}$.
    Iterating this operation for each of the $\binom{d}{2}$ constraints in $\Omega^{\inte}$, noting that the adjustments made to satisfy the
    constraint at $(i,j)$ impact at most $d^2$ other constraints and recalling \eqref{eq:branch}, we arrive at a collection $ ( a'_P: P \in \cP )$
    which is feasible for the LP such that 
    \[ \sum_{P \in \cP} \left| a_P - a'_P \right| \le 2d^{4} X'(k)^{-1/4}. \]
Note that $ \phi$ assigns weight to paths $P$ such that $ i_P +j_P > d$, while we have defined $a$ by truncating these paths as soon as they reach a position $(i,j)$ with $i + j = d+1$. By our choice of $d$ and the assumption that $\overline{\cD_{k}}$ holds, this truncation affects $\phi$ by at most $\eps$. The lower bound $X'(k) >M^{4/3}$ together with the assumption that $ M$ is sufficiently large establishes the bound $ |\phi(a)- \phi(a')| < \eps $.
We conclude that 
\[ \sum_{(i,j) \neq (1,1)} \frac{i}{i+j}\frac{ X_{i,j}(k)}{ X'(k)} \ge \sum_{P \in \cP}   \frac{i_P}{i_P+j_P}a_P - \eps = \phi(a) - \eps \\ 
\ge \phi( a') - 2\eps \ge 7 - 2\pi^2/3 - 2 \eps > 0.42. \]
\end{proof}

Using the linear programming based estimate from Lemma~\ref{lem:lower rho}, we now show that typically the event $\rho(T_n) > 0.42$ holds. 
\begin{cl} \label{cl:rho}
We have 
\[
\lim_{N\to\infty} \Pr\bigl(\exists n\ge N \text{ such that } \rho(T_n) \le 0.42 \bigr)=0. 
\]
\end{cl}
\begin{proof}
Fix~$M=M(N):=\floor{(\log N)^{1/2}}$, and recall that the 
parameter $d$ is defined in the beginning of this subsection.
Suppose that for all $n \ge N$ the following events hold:
\begin{equation}
X'(n) \ge X(n)/2,  \qquad X_{\ge d}(n) < \frac{10X(n)}{\sqrt{\log d}}, \qquad \overline{\hat\cL_M}, \quad \quad \text{ and } \quad X(N) >2 M^{4/3}.
\end{equation}
Then $X_{> d}(n) \le 10 X(n)/\sqrt{\log d} \le 20 X'(n)/\sqrt{\log d}$, 
and $X'(n) \ge X(n)/2 \ge X(N)/2 > M^{4/3}$ by monotonicity of $X(n)$, establishing $\overline{\cD_n}$.
By Lemma~\ref{lem:lower rho}, for sufficiently large~$M=M(N)$ we thus have $\rho(T_n)> 0.42$ for all $n \ge N$. 
Hence, for~$N$ sufficiently large we have
\begin{equation}\label{eq:cl:rho:bound}
\begin{split}
& \Pr\bigl(\exists n\ge N \text{ s.t.\ } \rho(T_n) \le 0.42 \bigr)\\
& \qquad \le \Pr(\hat\cL_M) + \Pr(X(N) \le 2 M^{4/3}) + \Pr\bigl(\exists n\ge N \text{ s.t.\ } X'(n) < X(n)/2 \bigr) \\
& \qquad \qquad + \Pr\bigl(\exists n\ge N \text{ s.t.\ } X_{\ge d}(n) \ge 10X(n)/\sqrt{\log d} \bigr) .
\end{split}
\end{equation}
As $N \to \infty$, using $2M^{4/3}=o(\log N)$ the last three probabilities in~\eqref{eq:cl:rho:bound} tend to~$0$ by Lemma~\ref{lem:t:X:lower}, Lemma~\ref{lem:large} and~\eqref{eq:X' versus X}.
We bound $ \Pr( \hat{\cL}_M) $ by noting that,
since~$d$ is fixed, we can use~\eqref{eq:positional} and~$M=\floor{(\log N)^{1/2}}$ to infer 
\[
\lim_{N \to \infty} \Pr(\hat\cL_M) \le \lim_{N \to \infty}\sum_{(i,j):i+j \le d}\Pr( \cL_{i,j,M} ) \le \lim_{N \to \infty}e^{ -\Omega\left( (\log N)^{1/4} \right)}=0,
\]
which in view of~\eqref{eq:cl:rho:bound} completes the proof of Claim~\ref{cl:rho}. 
\end{proof}

\begin{cl} \label{cl:oneone}
We have 
\[
\lim_{N\to\infty} \Pr\bigl(\exists n\ge N \text{ such that } X_{1,1}(n)<0.17X(n) \bigr)=0.
\]
\end{cl}
\begin{proof}
Let $\cH_k = \{\rho(T_k) \ge 0.42\}$ and $T=\log N$. 
We verify that $X$ has a $\cH_{k}$-upper-barrier at $\eta X_{1,1}$, 
where $\eta = (117+\sqrt{14025})/42 \approx 5.605$. 
For this purpose, we define
\[
W(k) = X(k)-\eta X_{1,1}(k) . 
\]

To estimate the one-step changes of~$W(k)$, we thus may restrict to the case where $U_{k+1} \in Z(k)$, i.e., where the first chosen vertex is in the extended inner tree. Note also that if the extended inner tree is a single vertex, then $\EE W$ is negative, so we may assume that the inner tree contains at least two vertices.
Furthermore, $W$ increases by $1$ when a leaf neighbor of a vertex in $ X_{1,1}$ joins $X$, decreases by at least $\eta-1$ when a leaf neighbor of a vertex in $X'$ joins the inner tree, and increases by $\eta$ when a 
vertex moves out of $ X_{1,1}$ by getting an additional leaf. 
Writing $w=w(v)$ for the unique inner-tree neighbor of~$v \in X_{1,1}(k)$ and
noting $d_{T_k}(w(v)) \ge 2$ it follows~that 
\begin{align*} 
| Z(k) | \cdot \EE[ \Delta W \mid \cF_k, U_{k+1} \in Z(k)] 
& \le 1 \cdot \hspace{-0.75em} \sum_{v \in X_{1,1}(k)}\frac{1}{2} - (\eta-1) \cdot \hspace{-0.75em}\sum_{v \in I_k \setminus X_{1,1}(k)}\frac{L_k(v)}{d_{T_k}(v)} \\
& \qquad \qquad +\eta \cdot \hspace{-0.75em}\sum_{v \in X_{1,1}(k)}\Bigl(1+\frac{1}{d_{T_k}(w(v))}\Bigr)\\
& \le \tfrac12 X_{1,1}(k) -(\eta-1)  \rho(T_k) \Bigpar{X(k)-X_{1,1}(k)} + \tfrac32 \eta X_{1,1}(k) .
\end{align*}
On $W(k) > 0 $ and $\cH_k$, using $\rho(T_k) \ge 0.42$ and $W(k)=X(k)-\eta X_{1,1}(k)>0$ it follows that 
\begin{align*} 
& | Z(k) | \cdot \EE[ \Delta W \mid \cF_k, U_{k+1} \in Z(k)] <  X_{1,1}(k) \cdot \Bigpar{\tfrac{1}{2} - 0.42(\eta-1)^2 +\tfrac{3}{2}\eta} = 0. 
\end{align*}
As in the proof of Lemma~\ref{lem:X11 versus X}, we have $|\Delta X|\le1$,  $|\Delta X_{1,1}|\le2$, $X(3)=1$, and $X_{1,1}(3)=0$, so the boundedness assumptions of Lemma~\ref{lem:barrier} hold. 
Recalling $T=\log N$, by applying the upper-barrier variant of \Cref{lem:barrier} (see Remark~\ref{rem:barrier})  we infer for all sufficiently large~$N$ that
\begin{equation}\label{eq:lem:barrier:2}
\begin{split}
\Pr \Biggl(\exists t \ge T \text{ s.t.\ }  X(i_t) > \eta X_{1,1}(i_t) + t^{3/4} \text{ and } \bigcap_{\sqrt{t} \le j \le t} \cH_{i_j} \Biggr) \le e^{-\Omega(\sqrt{\log N})}.
\end{split}
\end{equation}

We now transfer estimate~\eqref{eq:lem:barrier:2} to ordinary time.
Since $1-0.17\eta \ge 0.04$, whenever $X_{1,1}(n) < 0.17 X(n)$, $X(n) \ge t(n)/7$ and $t(n)$ is sufficiently large, it follows that 
\[
W(n) > (1-0.17\eta) X(n) \ge (1-0.17\eta) t(n)/7 > t(n)^{3/4} .
\]
Since $X$ and $X_{1,1}$ are determined by the extended inner tree, we have $W(n) = W(i_{t(n)})$. 
Moreover, $t \ge T$ implies $i_j \ge j \ge \sqrt{T}$ for all $\sqrt{t} \le j \le t$. 
Using monotonicity of $t(n)$, it follows that 
\begin{equation}\label{eq:transfer:1}
\begin{split}
& \Pr\bigl(\exists n\ge N \text{ s.t.\ } X_{1,1}(n)<0.17X(n) \bigr)\\
& \qquad \le \Pr\bigl(t(N) < T\bigr) + \Pr(\exists n\ge \sqrt{T} \text{ s.t.\ } t(n) > 7X(n) \text{ or } \overline{\cH_n}\bigr)\\
& \qquad \qquad + \Pr\Bigl(\exists t\ge T \text{ s.t.\ } X(i_{t})> \eta X_{1,1}(i_t)+t^{3/4} \text{ and } \bigcap_{\sqrt{t} \le j \le t} \cH_{i_j}  \Bigr) .
\end{split}
\end{equation}
As $N \to \infty$, using $T=\log N$ the last three probabilities in~\eqref{eq:transfer:1} tend to~$0$ 
by Lemma~\ref{lem:t:X:lower}, Claims~\ref{cl:X versus t} and~\ref{cl:rho} as well as~\eqref{eq:lem:barrier:2}, completing the proof of Claim~\ref{cl:oneone}.  
\end{proof}

\subsection{Lower bound proof}\label{sec:size:lower:proof}
We now proceed to prove the lower bound~\eqref{eq:theory:inner:Pr}, which is based on a martingale drift argument. 
In view of Claims~\ref{cl:rho} and~\ref{cl:oneone} we introduce the auxiliary event 
\[
\cA_k = \bigcpar{\rho(T_k) > 0.42} \cap \bigcpar{X_{1,1}(k) \ge 0.17X(k)} .
\]
By~\eqref{eq:basic expectation} and $X'(k) = X(k) - X_{1,1}(k)$, 
on~$\cA_k$ we have 
\begin{equation}
\label{eq:basic expectation:2}
\begin{split}
k \cdot \EE[ \Delta X \mid \cF_k] & \ge \tfrac12 \cdot X_{1,1}(k) + 0.42 \cdot X'(k) \\
& = 0.08 \cdot X_{1,1}(k) + 0.42 \cdot X(k) > 0.433 \cdot X(k). 
\end{split}
 \end{equation}
Fix a sufficiently small constant $\eps \in (0,0.1)$ such that 
\[
(0.433-\eps/2)(1-\eps) -\eps/2 \ge 0.431.
\]
For sufficiently large~$N$, we then define 
\[
T=\ceil{N^{\eps}} \qquad \text{ and } \qquad M:=\eps \log N. 
\]
Starting with step $T$, we now consider the sequence of random variables
\[
Y(k) = \log\Bigpar{\frac{X(k)}{X(T)}}-(0.433-\eps/2) \log\Bigpar{\frac{k}{T}}, 
\]
which we stop when we reach a step $k \ge T$ such that he event $\cA_k$ does not hold or $X(T) < M$. 
Note that $Y(T)=0$. 
Since $\Delta X \in \{0,1\}$ we have $\log X(k+1)-\log X(k) = \Delta X \cdot \log\bigpar{1+1/X(k)}$. 
Using~\eqref{eq:basic expectation:2} together with the elementary inequality $x-x^2 \le \log(1+x) \le x$ for $x \ge 0$, we infer before stopping~that 
\begin{equation}\label{eq:change:log}
\begin{split}
k\EE[ \Delta Y \mid \cF_k] & \ge 0.433 X(k) \cdot \log\Bigpar{1+\frac{1}{X(k)}} - (0.433-\eps/2) k\log\Bigpar{1+\frac{1}{k}}\\
& \ge \bigpar{0.433 - 0.433/X(k)} - \bigpar{0.433-\eps/2}\\
& \ge \eps/2 - 0.433/M > 0,
\end{split}
\end{equation}
where the last inequality holds for $N$ sufficiently large. 
Using $\Delta X \in \{0,1\}$, with similar reasoning as for~\eqref{eq:change:log} it also follows before stopping that 
\[
Y(k+1) - Y(k) \le \log\Bigpar{1+\frac{1}{X(k)}} \le \frac{1}{X(k)} \le \frac{1}{M},
\]
and, using $0.433-\eps/2 \le 1$, we obtain
\[
Y(k+1) - Y(k) \ge -(0.433-\eps/2) \log\Bigpar{1+\frac{1}{k}}  \ge -\frac{1}{k} .
\]
After stopping, the increments are zero. 
Hence $Y$ is a submartingale with respect to $(\cF_n)_{n \ge T}$ with $Y(T)=0$, 
and for every $k \ge T$ we have 
\[  -\frac{1}{k} \le Y(k+1) - Y(k) \le \frac{1}{M}.\]
Note that $k \ge T$ implies $ 1/k \le 1/M$. 
Applying a Freedman-type submartingale inequality (see Lemma~\ref{lem:subb} in Appendix~\ref{sec:concentration} for concreteness) to $Y(T), \ldots, Y(n)$, since $\eps$ is a constant we conclude for $n \ge N$ (and thus $n \ge T$) that 
\begin{equation}\label{eq:theory:inner:lower:prob}
\Pr \left( Y(n) < - \tfrac{\eps}{2} \log n \right) \le \exp \left\{ - \frac{ \Omega(\eps^2 \log^2 n)}{\sum_{T \le k \le n}\frac{1}{k M}}    \right\} \le n^{-\Omega(\log N)}.
\end{equation}
Using a union bound argument, we obtain
\begin{equation}\label{eq:theory:inner:lower:prob:2}
\Pr\left( \exists n \ge N \text{ such that } Y(n) < - \tfrac{\eps}{2} \log n\right) 
\le \sum_{n \ge N} n^{-\Omega(\log N)} \le O(1) \cdot N^{1-\Omega(\log N)}.
\end{equation}

We now relate $X(n)$ and $Y(n)$ for any $n \ge N$.  
To this end we suppose that $X(T) \ge M=\eps \log N$, and that $\cA_k$ holds for all $k \ge T$. 
By definition the sequence $Y(n)$ never stops on this event. 
Hence, if $Y(n) \ge -\tfrac{\eps}{2} \log n$, then using $T \le 2N^{\eps} \le 2n^{\eps}$ we have 
\begin{equation*}
\begin{split}
\log X(n) & = Y(n) +\log X(T) +(0.433-\eps/2) \log\Bigpar{\frac{n}{T}}\\
& \ge \Bigpar{-\tfrac{\eps}{2} + (0.433-\eps/2)(1-\eps)}\log n + \log(\eps \log N) - (0.433-\eps/2) \log(2)\\
& > 0.43 \log n 
\end{split}
\end{equation*}
whenever $N$ is sufficiently large. 
It follows that 
\begin{equation}\label{eq:theory:inner:lower:2}
\begin{split}
\Pr\left( \exists n \ge N \text{ such that } X(n) \le n^{0.43}\right) 
& \le \Pr\bigl(X(T) < M) + \Pr\bigl(\exists n\ge T \text{ such that } \overline{\cA_n})\\
& \qquad  + \Pr\left( \exists n \ge N \text{ such that } Y(n) < - \tfrac{\eps}{2} \log n\right) . 
\end{split}
\end{equation}
As $N \to \infty$, using $T=\ceil{N^{\eps}}$ and $M \le \log T$
the last three probabilities in~\eqref{eq:theory:inner:lower:2} tend to~$0$ 
by Lemma~\ref{lem:t:X:lower}, Claims~\ref{cl:rho} and~\ref{cl:oneone}, as well as~\eqref{eq:theory:inner:lower:prob:2}. 
This completes the proof of~\eqref{eq:theory:inner:Pr} and thus the lower bound in Theorem~\ref{theory:inner}.

\section{Anticoncentration}\label{sec:anti}

Before proving \Cref{theory:anti}, we record a two preliminary results. Let $\cS_k$ be the event that the Random Friend Tree on $k$ vertices is a star, and let $v$ be the degree two vertex of $T_3$.
\begin{prop}\label{prop:grow}
    With $k$ fixed, let $m_n$ and $q_n$ be respectively the median and first quartile value of $X(n)$ conditioned on $\cS_{k}$. For any $C$ and $k$ there are $M = C^{O(1)}$ and $n_0$ such that $q_n > Cm_{n/M}$ for $n > n_0$. 
\end{prop}
\begin{proof}
    Choose $M = C^{O(1)}$ so that $(5/4)^{\log_2 M} >C$. Let $\cR_N$ be the event that $\rho(T_n) \geq 0.42$ and $X(n) > \log n$ for all $n \geq N/M$. Use \Cref{cl:rho} and \Cref{lem:t:X:lower} to find $n_0$ large enough that $\Pr(\cR_{n_0/M}) > 1 - 1/(5k)$. Additionally choose $n_0$ large enough that $\log(n_0/M) > C$. Set $ \cR = \cR_{ n_0/M}$.
    Since $\Pr(\cS_k) = 2/(k-1)$, we have
    \[\Pr(\neg \cR \mid \cS_k) = \frac{\Pr(\neg \cR \cap \cS_k)}{\Pr(\cS_k)} < 1/10.\]
    For the remainder of this proof we condition on the event $ \cS_k$.

    For $ \ell \in [n/M, n)$, say that there is a success at step $\ell+1$ if $U_{\ell+1} \in I_\ell$ and $W_{\ell+1}$ is a leaf; in other words, there is a success if $X(\ell+1) = X(\ell)+1$. If $\rho( T_\ell) \geq 0.42$ at step $\ell$, then the probability of success at time $\ell+1$ is at least $0.42X(\ell)/ \ell$. For $i = 1,\dots, \log_2 M$, let $S_i$ count the number of successes between time $n2^{i-1}/M$ and $n2^i/M$. Note that on the event $ \cR$, and assuming $ n \ge n_0$, the random variable $S_i$ is greater than $ T_i:= \sum_{\ell = 2^{i-1}n/M}^{2^in/M-1} \xi_\ell$, where $ \xi_\ell$ is a bernoulli random variable with success probability $ 0.42 X(2^{i-1}n/M)/ \ell$. We have 
	\[\EE[T_i] =\sum_{\ell = 2^{i-1}n/M}^{2^in/M-1} \frac{0.42X(2^{i-1}n/M)}{\ell} \ge (0.42)X(2^{i-1}n/M)\log 2 >  0.28X(2^{i-1}n/M).\]
	Standard martingale concentration arguments imply 
	\[\Pr(T_i \le X(2^{i-1}n/M)/4 ) = \exp[-\Omega(X(2^{i-1}n/M))]< \exp[-\Omega(X(n/M))]< \exp[-\Omega(C)].\]
	Let $\cH_n$ be the event that for each $i = 1,\dots, \log_2 M$ we have $X(2^i n/M) > (5/4)X(2^{i-1}n/M)$. Then $\Pr(\cH_n) > 1 - \log_2M \exp[-\Omega(C)] - 1/10$, and in $\cH_n$ we have $X(n) > (5/4)^{\log_2 M} X(n/M) = CX(n/M)$.

    Therefore
    \[\Pr(X(n) \leq Cm_{n/M}) \leq \Pr(X(n/M) < m_{n/M}) + \Pr(\neg\cH)< 1/2 + 1/10 + o_M(1)< .75\]
    so we find
    \[q_n > Cm_{n/M}.\]
\end{proof}

Let $\cD_k \subseteq \cS_k$ be the event that there is no $t \ge k$ with $U_t = v$ and $W_t$ a non-leaf. 
\begin{lem}\label{lem:norep}
    \[\Pr(\cD_k \mid \cS_k) > 1 - o_k(1).\]
\end{lem}
\begin{proof}
    We start with a claim which may be of independent interest.
    \begin{cl} \label{cl:success}
         Let $\cB$ be the event that there is $n$ such that $d_{I_n}(v) > 4 \log d_n(v)$. Then
        \[\Pr(\cB\mid \cS_k) < o_k(1).\]
    \end{cl}
    \begin{proof}
        We consider the individualized randomness at $v$
        viewed as being generated after the tree reaches a start with $k$ leaves. The main observation is that if $v$ is at position $(i,j)$, then the probability that $v$ moves to position $(2i + j, j)$ before the next $L$ step of the trajectory is exactly $1/2$. We divide the trajectory of $v$ into intervals. The first interval begins when $v$ is at position $ (k,1)$, and we end the interval that begins with $v$ at position $ (i,j)$ after an $L$ appears in the trajectory or when we arrive at position $ (2i+j,j)$. If the $ a^{\rm th}$ interval begins with $v$ in position $(i,j)$ we define $Y_a \in \{-1,1\}$ to be $1$ if $v$ moves to $(2i + j, j)$ and $-1$ if an $L$ appears before $v$ reaches this position. Note that $S_b = \sum_{a \leq b} Y_a$ is the usual random walk on the integers and $(S_b + b)/2$ is the number of $a$'s such that $Y_a = 1$. Moreover, if $c(n)$ is the largest $c$ such that $Y_c$ is determined by $T_n$, then 
        \[|L_n(v)| > k+ 2^{(S_c + c)/2} \qquad \text{and} \qquad d_{I_n}(v) = (c - S_c)/2 \leq c.\]
        Thus the event $d_{I_n}(v) > 4 \log d_n(v)$ requires 
        \[2^{c/4} > k + 2^{(S_c + c)/2},\]
        which can only happen if $c > 4 \log_2 k$ and $S_c < -c/2$. But the usual Chernoff bound says
        \[\Pr(\exists c > \log k: S_c < -c/2) < \exp[-\Omega(\log k)].\]
    \end{proof}
    Given this claim, let $J_j = \{t : d_t(v) = j\}$ denote the interval of time that the degree of $v$ is $j$, and let $\cJ_j$ be the event that there is $t \in J_j$ such that $U_t = v$ and $W_t$ a non-leaf. Let $A_j = |\{t \in J_j: U_t = v\}|$, so that  
    \[\Pr(\cJ_j \cap \neg\cB) \le 
    \sum_N \Pr(\{A_j = N\}\cap \neg \cB) N\frac{4 \log j}{j}.\]
    Note that $\neg \cB$ implies $U_t \in L_t(v)$ is $j - 4\log j$ times as likely as $U_t = v$. Thus for $j$ large enough that $j - 4\log j > j/2$, inside $\neg \cB$ we can couple $A_j$ with a geometric variable with success probability at most $2/j$; this gives (for large enough $j$)
    \[\sum_N \Pr(\{A_j = N\}\cap \neg \cB) N \le 2/j,\]
    so with the previous line we have 
    \[\Pr(\cJ_j \cap \neg\cB) \le \frac{8 \log j}{j^2}\]
    for large enough $j$. Summing over $j \ge k$ and using \Cref{cl:success} gives
    \[\Pr(\cD_k \mid \cS_k) = 1 - o_k(1).\]
\end{proof}
\begin{proof}[Proof of \Cref{theory:anti}]
     Choose some sufficiently small $\plac > 0$ (independent of $C$) and use \Cref{lem:norep} to find $k_0$ such that
\[\Pr(\cD_{k} \mid \cS_{k}) > 1 - \plac\]
for all $k \geq k_0$. Note that we can take $\plac$ and $k_0$ to be absolute constants.	We take $n_0$ and $M = C^{O(1)}$ as in \Cref{prop:grow}.
    
    Let $q_n$ be the first quartile value of $X(n)$ conditioned on $ \cS_{k_0}$ (i.e.\ $X(n)$ 
    on the RFT being a star after $k_0$ steps). If $q_n \not\in [a_n, Ca_n]$ we are done since $\Pr(\cS_{k_0}) = \Omega(1)$. So we may assume that $q_n \leq Ca_n$, and recall that \Cref{prop:grow} implies $M = C^{O(1)}$ and  $m_{n/M} < a_n$ for all $n > n_0$.

    We will appeal to the following coupling in the remainder of the proof: Let $T'$ and $\tilde{T}$ be random friend trees initialized as stars with $16k_0M$ and $k_0$ vertices respectively; let the centers of these stars be $v'$ and $\tilde{v}$. We define a coupling between $T'$ and $\tilde{T}$ by maintaining an injection $\phi$ of $V(\tilde{T})$ into $V(T')$ that maps $\tilde{v}$ to $v'$. We say that the injection
    'fails' if there is a step in which $v'$ or $ \tilde{v}$ gets a new neighbor in the inner tree. After failure of the injection we define the coupling and $ \phi$ arbitrarily. Before failure the map $ \phi$ is an embedding that provides an isomorphism between the inner trees defined. (In fact, until the injection fails the set 
    $ V(T') \setminus \phi( V(\tilde{T}))$ is a collection
    of leaves attached to $v'$.) 
    The coupling and injection are defined as follows (before failure of the injection).
    Let $T'(m)$ and $\tilde{T}(m)$ be the trees after $m$ steps of the coupling. For the $(m+1)^{\rm th}$ step of the coupling, we first choose $U$, a uniform vertex from $T'(m)$. If $U$ is not in the image of $\phi$, then $U$ is a leaf attached to $v'$ and we add a new leaf to $v'$ and proceed to the next step of the coupling. Otherwise, if $U \neq v'$, we let $W$ be a random neighbor of $\phi^{-1}(U)$ in $\tilde{T}$ and add a new leaf to $W$ in $\tilde{T}$ and to $\phi(W)$ in $T'$. 
    Lastly, if $U = v'$, then we let $W$ be a random neighbor of $U$ in $T'$ and $\tilde{W}$ a random neighbor of $\phi^{-1}(U)$ in $\tilde{T}$, and add new leaves to $W$ in $T'$ and to $\tilde{W}$ in $\tilde{T}$. Recall that we define failure of the injection to mean that $U = v'$ and either $W$ or $\tilde{W}$ are non-leaves. If the injection does not fail at a given step of the coupling, it is clear how to define $\phi$ in the next step.    
    Let $\cW$ be the event that the injection does not fail; applying \Cref{lem:norep} and our choice of $k_0$ to both $T'$ and $ \tilde{T}$, we have
    \beq{eq:cW}
        \Pr(\cW) \geq 1 - 2\plac.
    \enq
   
    Under the coupling we identify $T_n$ conditioned on $\cS_{16k_0M}$ with $T'$, we set $ \tilde{X}(n) $ equal to
    the number of vertiex in the inner tree of $ \tilde{T}$  when $|V(T')|=n$, and
    for clarity we use $ \Pr'( \cdot)$ for the coupled probability space. Note that if the injection
    has not failed when $ |V(T')| = n$ then we have $ X(n) = \tilde{X}(n)$. We have
    \begin{multline*}
    \Pr(X(n) < a_n) \ge \Pr(X(n) < a_n \mid \cS_{16 k_0 M}) \, \Pr(\cS_{16k_0M}) \ge \Pr'(\{X(n) < a_n\} \cap \cW ) \, \Pr(\cS_{16 k_0 M})\\
    = \Pr'( \{ \tilde{X}(n) < a_n \} \cap \cW) \, \Pr( \cS_{16 k_0 M}).\end{multline*}
    Since
    \[\Pr(\cS_{16 k_0 M}) = \frac{2}{16k_0M - 1} = \Omega(1/M) = C^{-O(1)},\]
    it suffices to show that
    \[\Pr'(\{\tilde{X}(n) < a_n\} \cap \cW) = \Omega(1).\]
    For this, we let $ s(n)$ be the number of vertices in $ \tilde{T}$ when $ |V(T')|=n$ and write
    \begin{align*}
    \Pr'(\{\tilde{X}(n) < a_n\} \cap \cW) &\geq \Pr'(\tilde{X}(n) < a_n) - \Pr'(\neg \cW)\\
    & \ge \Pr'(\tilde{X}(n) < a_n \mid s(n) \leq n/M) \, \Pr'(s(n) \leq n/M) - \Pr'(\neg \cW)\\
    & \ge \Pr( X( n/ M) < a_n \mid \ \cS_{k_0}) \, \Pr'( s(n) \leq n/M ) - \Pr'( \neg \cW) \\
    &\geq (1/2)\Pr'(s(n) \leq n/M) - \Pr'(\neg \cW);
    \end{align*}
    the third inequality uses the fact that $ \tilde{X}(n)$ is distributed as $ X( s(n))$ conditioned on $ \cS_{k_0}$ and the fact that $ X(n)$ is increasing in $n$, and
    the last inequality uses the definition of $M$ as an integer such that $m_{n/M} < a_n$ for all sufficiently large $n$.
    
    To finish, recall that \eqref{eq:cW} states that $\Pr'(\neg \cW) \leq 2\plac$ where $\plac$ is a small constant to be chosen, so we just need to show that
    \beq{WL}\Pr'(s(n) \leq n/M) > \Omega(1).\enq
    For this, observe that before failure of the injection $|V(\tilde{T})|$ 
    grows exactly when $U$ is in $\phi(\tilde{T})$. So the probability that 
    $|V(\tilde{T})|$ grows at a given step of the coupling is 
    \[|V(\tilde{T})|/|V(T')|.\]
    Let $\cR$ be the event that $|V(\tilde{T})|/|V(T')| < 1/(4M)$ for the entirety of the coupling. We show 
    \beq{eq:R}\Pr'(\cR) > 3/4 - \Pr( \neg \cW),\enq
    which completes the proof.
    Inequality~(\ref{eq:R}) is a classical fact once we observe that $(|V(T') \setminus \phi(\tilde{T})|, |\phi(\tilde{T})|)$ follows the distribution of P\'olya's Urn: observe that in the $m^{\rm th}$ step of the coupling, if $U \in V(T') \setminus \phi(\tilde{T})$, then $|V(T') \setminus \phi(\tilde{T})|$ increases by one, while if $U \in \phi(\tilde{T})$, then $|\phi(\tilde{T})|$ increases. So the distribution of $(|V(T') \setminus \phi(\tilde{T})|, |\phi(\tilde{T})|)$ after $n - 16k_0M$ steps is the same as P\'olya's Urn initialized at $(16k_0M - k_0, k_0)$.
    The fraction $|V(\tilde{T})|/|V(T')|$ stopped on the event $ \neg \cW$ is therefore a martingale 
    initialized with value $1/(16M)$, and Doob's maximal inequality gives 
    \[\Pr(\neg \cR) \leq 1/4 + \Pr( \neg \cW)\]
    as desired.
\end{proof}

\section{Degree sequence}\label{sec:degreesequence}
In this section we establish the degree lower bound Theorem~\ref{theory:degree sequence}
by focusing on the number~$X_{i,1}(n)$ of vertices of $T_n$ with $i$ leaf neighbors and $1$ non-leaf neighbor. 
In order to remove the influence of internal steps, we define
$ X'_{i,1}(n)$  
to be the number of vertices $v$ contributing to $ X_{i,1}(n)$ with the
property that the vertex in the inner tree adjacent to $v$ has not  
been chosen as $ U_k$ since the step on which $v$ entered the inner tree. In order to exclude pathological boundary cases, we do not count the first two vertices that enter the inner tree toward $ X_{i,1}'$ for any $i$.
Note that $ X_{i,1}(n) \ge X'_{i,1}(n)$. 
Since the number of vertices with degree $d$ satisfies $X_{d} \ge X_{d-1,1}(n)$, for the proof of Theorem~\ref{theory:degree sequence} it thus suffices (cf.~Lemma~\ref{lem:as}) to prove for fixed $a \ge 2$ that
\begin{equation}\label{eq:theory:degree sequence:Pr}
\lim_{N \to \infty} \Pr\left( \exists n \ge N \text{ such that } X'_{a,1}(n) \le X(n) \cdot c/a^{C}\right) = 0 ,
\end{equation}
where $c,C>0$ are constants that do not depend on $a$.

Throughout this section, we will repeatedly use the following observation
\begin{obs}\label{obs:disj} For each $v \in T_n$ there is at most one neighbor $w$ of $v$ with $w$ contributing to $\sum_{i \ge 1} X_{i,1}'$. This holds since receiving a new neighbor contributing to $\sum_{i \ge 1} X_{i,1}'$ requires removing any existing neighbor contributing to $\sum_{i \ge 1} X_{i,1}'$.
\end{obs}

We begin by showing that it is unlikely for
$ X'_{1,1}(n)$ to be small relative to 
$ X_{1,1}(n)$ when $n$ is large.
\begin{cl} \label{cl:oneoneprime} 
\[ \lim_{N \to \infty} \Pr\bigpar{\exists n >N \text{ such that } X'_{1,1}(n) < X_{1,1}(n)/4 } = 0 \]
\end{cl}
\begin{proof}
We show
that $X'_{1,1}$ has a lower barrier at $ \frac{1}{\eta} X_{1,1}$ with $\eta=3$. The
variable $\eta$ is introduced to clarify the role of this constant in the calculations.
Let 
\[ Y(\ell) = \eta X'_{1,1}(i_\ell) - X_{1,1}(i_\ell).\]
When showing that this variable satisfies the submartingale condition on the event $Y<0$, we restrict our attention to
situations in which $U_k$ is in $ X_{1,1} $ or adjacent to $ X_{1,1}$. Note that when a leaf whose neighbor
in the inner tree has degree at least 3 joins the inner tree the variable
$Y$ changes by $ \eta -1 >0$ as both $ X_{1,1}'$ and $ X_{1,1}$ increase by 1.
We do not include this effect in our calculations as we have no bounds on the 
probability of this event; we simply use linearity of expectations and the fact that
this change is positive.

Focusing for the remainder of the expected changes computation on situations in which $ U_k $ is in $ X_{1,1}$ or adjacent to $ X_{1,1}$,
let $A$ be the set of vertices counted by $ X_{1,1}'$, let $ A_{\rm leaf}$ be the leaf neighbors of the vertices in $A$, and let $ A_{\rm inner}$ be the inner-tree
neighbors of vertices in $A$. Note that (using \Cref{obs:disj}) $\Delta X_{1,1}$ and $\Delta X_{1,1}'$ are restricted to $\{-1,0,1\}$. Let $B$ be the set of vertices counted
by $ X_{1,1} - X'_{1,1}$ and define $ B_{\rm leaf}$ and $ B_{\rm inner}$
analogously. We have
\begin{align*}
U_k \in A_{\rm leaf} \ \ & \Rightarrow \ \ \Delta Y = 1 - \eta \\
U_k \in A_{\rm inner} \text{ and } W_k \in A \ \ & \Rightarrow \ \ \Delta Y = 1 - \eta \\
U_k \in A_{\rm inner} \text{ and } W_k \not\in A \ \  & \Rightarrow \ \ \Delta Y \ge - \eta\\ 
U_k \in B_{\rm leaf} \ \ & \Rightarrow \ \ \Delta Y = 1\\
U_k \in B \text{ and } W_k \in B_{\rm leaf} \ \ & \Rightarrow \ \ \Delta Y = \eta 
\end{align*}
Note that since $\eta > 1$, the event $ \Delta Y < 0 $ requires that either $X_{1,1}'$ decreases (requiring $U_k \in A_{\rm inner} \cup A_{\rm leaf}$) or $X_{1,1}'$ does not change and $X_{1,1}$ increases, which can only happen if in adding a new vertex to $X_{1,1}$ - which is necessarily in $X'_{1,1}$ - we also removed a vertex from $X_{1,1}'$, so in fact $U_k \in A_{\rm inner}$ and $W_k$ is a leaf, which is covered by the third implication above. So all possibilities for these scenarios are covered above, and in all cases not considered (in which we may not be able to understand probabilities) we have $\Delta Y \geq 0$, so we may omit these events from our analysis. Note that we have
\begin{align*}
|Z(\ell)| \cdot \Pr( U_k \in A_{\rm leaf} )& = X'_{1,1} \\
|Z(\ell)| \cdot \Pr( U_k \in A_{\rm inner} \text{ and } W_k \in A )  & = \gamma X'_{1,1}  \\
|Z(\ell)| \cdot \Pr(  U_k \in A_{\rm inner} \text{ and } W_k \not\in A   )  & = (1 - \gamma)X'_{1,1}  \\
|Z(\ell)| \cdot \Pr( U_k \in B_{\rm leaf} )& = X_{1,1} - X'_{1,1} \\
|Z(\ell)| \cdot \Pr( U_k \in B \text{ and } W_k \in B_{\rm leaf} ) & = \frac{1}{2} \left( X_{1,1} - X'_{1,1} \right)
\end{align*}
where 
\[ \gamma = \frac{1}{ X'_{1,1}} \sum_{v \in A_{\rm inner}} \frac{1}{ d_{T_{i_\ell}}(v)} \ge 0.\]
Combining these expressions, and assuming $ \eta X_{1,1}' < X_{1,1} $, we have
\begin{multline*} \EE[ Y(\ell+1) - Y(\ell) \mid Y(\ell) < 0] \ge \frac{ X_{1,1}}{ |Z(\ell)|}\left( \frac{\eta}2 + 1 \right) - \frac{ X'_{1,1}}{ |Z(\ell)|}  \left( \frac{5 \eta}{2} - \gamma \right)  \\
 >\frac{ X'_{1,1} }{2 |Z( \ell)|} \left( \eta( \eta +2) - 5 \eta   \right)
= \frac{ X'_{1,1} }{2 |Z(\ell)|} \left( \eta ( \eta -3)  \right) = 0.
\end{multline*}
Setting $ T = \log N$ and
applying Lemma~\ref{lem:barrier}, we find that
\[
\begin{split}
\Pr \Biggl(\exists t \ge \log N \text{ s.t.\ }  X'_{1,1}(i_t) <  X_{1,1}(i_t)/3 - t^{3/4}\Biggr) \le e^{-\Omega(\sqrt{\log N})}.
\end{split}
\]
Thus
\[
\begin{split}
& \Pr\bigl(\exists n\ge N \text{ s.t.\ } X'_{1,1}(n)< X_{1,1}(n)/4 \bigr)\\
& \qquad \le \Pr\bigl(t(N) < T\bigr) + \Pr(\exists k\ge T \text{ s.t.\ } t(k) > 7X(k)\bigr) + \Pr(\exists k \ge T \text{ s.t.\ } X_{1,1}(k) < 0.17X(k))\\
& \qquad \qquad + \Pr\Bigl(\exists t\ge T \text{ s.t.\ } X'_{1,1}(i_t) <  X_{1,1}(i_t)/3 - t^{3/4}\Bigr) .
\end{split}
\]
Recalling Lemma~\ref{lem:t:X:lower}, Claim~\ref{cl:X versus t}, and Claim~\ref
{cl:oneone} completes the proof.
\end{proof}

Now we consider $ X'_{a,1}$ for $ a \ge 2$ fixed. We establish a lower bound
on $ X'_{a,1}$ by establishing bounds on $ X'_{b,1} $ for $ 2 \le b \le a$.
As $ X'_{b,1}$ can change on steps $k$ in which $ U_k$ is not in the
extended inner tree, we need to adjust the definition of the sequence $ i_1, \dots$ from \Cref{sec:pre:time}. For our fixed $a \ge 2$, let $ \hat{Z}(k)= \hat{Z}_a(k)$ be the
vertex set of the extended inner tree together with the set of leaves that are attached to vertices
counted by $ X'_{b,1}(k)$ such that $ 2 \le b \le a$. 
Let $\hat{i}_1 = \hat i_{1,a}, \hat{i}_2 = \hat i_{2,a}, \dots $ be
 the steps in which $ U_k $ is in $ \hat{Z}_a(k-1)$, and let $t_a(n) = \max\{j: \hat i_j \leq n\}$. Note that \Cref{lem:barrier} holds with $ i_t$ replaced with
 $ \hat{i}_t = \hat{i}_{t,a}$. We also note that the bound that we
 establish on $ X'_{b,1}(k)$ en route to bounding $ X'_{a,1}(k)$ may be slightly
 different than the bound we establish on $ X'_{b,1}(k)$ itself as we work
 in a different auxillary time $ \hat{i}$.

In order to state the technically precise version of Theorem~\ref{theory:degree sequence}, 
we define the sequence $ \xi_2, \xi_3, \dots$ via
\[ a\xi_a = 58 + a + \frac13 - \frac{1}{a+1}. \]
Note that $ \xi_2 = 30$, $ \xi_{a+1} < \xi_a $ and $ \xi_a$ converges to 1 in the limit. Our main technical result in this section is the following. 
\begin{cl}\label{cl:aa-1} Let $ a \ge 2$ be fixed. For $ 2 \le b \le a$ set $T_b = \prod_{b=2}^a (\log \log N)^{2^b}$. For $ b =2, \dots, a$ we have
\[ \lim_{N \to \infty} \Pr\left( \exists t \ge T_b \text{ such that } \xi_b X'_{b,1}(\hat{i}_{t,a})< X'_{b-1,1}(\hat{i}_{t,a}) - t^{3/4} \right) =0.  \]
\end{cl}

In preparation for the proof of \Cref{cl:aa-1}, we make two observations
regarding the time $ t_a(n)$.
Using the fact that $t_a(n) \ge t(n)$ and applying \Cref{lem:t:X:lower} we have
 \begin{cl}\label{cl:tatime}
     \[\lim_{N \to \infty} \Pr\left(\exists n \ge N: \min\{t_a(n),X(n)\} \le 1.1 \log n \right) = 0.\]
 \end{cl}
 \noindent
Moreover, letting $\ell_a(n)$ be the number of steps $k\leq n-1$ for which $U_k$ is a leaf adjacent to a vertex in $X_{1,1}(k)$ or $ X'_{b,1}(k)$ such that $ 2 \le b \le a$, we have
\[t_a(n) =  X(n) + m(n) + \ell_a(n) - 1\]
since each step in which $U_k \in \hat Z_a(k)$ either increments $X$, $m$, or $\ell_a$, and $t_a(3) = 0$. But note that $\ell_a(n) \leq aX(n)$ deterministically, since each every vertex in $ X'_{b,1}(k)$ such that $ 1 \le b \le a$ can be adjacent to $U_k$ at most $b$ times. This observation, together with \Cref{lem:m versus X}, gives the following.
 \begin{cl}\label{cl:taX}
\[ \lim_{N \to \infty} \Pr( \exists n \ge N \text{ such that } t_a(n) >  (6 + a)X(n) ) = 0.\]
 \end{cl}
\noindent

\begin{proof}[Proof of \Cref{cl:aa-1}]
We first establish barrier conditions for certain random variables, proceeding by induction on $a$. Let ${\mathcal K}_{1,k}$ be the event $ X_{1,1}(k) \ge X(k)/6$ and $ X'_{1,1}(k) \ge X_{1,1}(k)/4 $.
We begin by showing that $ X'_{2,1}$ has a $ {\mathcal K}_{1,k}$-lower-barrier at $\frac{1}{30} X'_{1,1}$. Consider
\[ Y(\ell) = \xi_2 X'_{2,1}(\hat{i}_\ell) - X_{1,1}'( \hat{i}_\ell), \]
where $ \hat{i}_\ell= \hat{i}_{\ell,a}$.
Let $A$ be the set of vertices counted by $ X_{1,1}'$, let $ A_{\rm leaf}$ be the leaf neighbors of the vertices in $A$, and let $ A_{\rm inner}$ be the inner-tree
neighbors of vertices in $A$. Let $C$ be the set of vertices counted
by $X'_{2,1}$, 
and define $ C_{\rm leaf}$ and $ C_{\rm inner}$
analogously. Observe that the sets $A, A_{\rm leaf},A_{\rm inner}, C,  C_{\rm leaf}, C_{\rm inner}$ are pairwise disjoint (recalling the convention that
the first two vertices that enter the inner tree to do contribute 
to $ X_{i,1}'$) and that $\Delta X'_{i,1} \in \{-1,0,1\}$. We write
$ \Delta Y = S_1 + S_2$ where $ S_1$ is the contribution coming from the
creation of new vertices in $ X_{1,1}'$ in steps where $ U_k$ is
a vertex in the inner tree other than a vertex in $ X_{1,1}$. Note that the
contribution to $ \Delta Y$ in this scenario is alway $-1$. 
Furthermore, if $ U_k \in A_{\rm inner} \cup C \cup C_{\rm inner}$ there
may be contributions to both $S_1$ and $ S_2$, but we can treat these contributions
separately by linearity of expectations. Observe that
\begin{align*}
U_k \in A_{\rm inner} \ \ & \Rightarrow \ \ S_2= 1  \\
U_k \in A_{\rm leaf} \ \ & \Rightarrow \ \ S_2 = 1 + \xi_2 \\
U_k \in C_{\rm leaf}\ \ & \Rightarrow \ \ S_2 =  - \xi_2 \\
U_k \in C_{\rm inner} \ \ & \Rightarrow \ \ S_2 =  - \xi_2 \\
U_k \in C \text{ and } W_k \in C_{\rm leaf} \ \ & \Rightarrow \ \ S_2 = -\xi_2. 
\end{align*} 
Note that conditioning on $ U_k \in \hat{Z}_a(k-1)$ we have
\[  | \hat{Z}_a| \Pr( S_1 = -1 )  =  \rho X' + (1/2)( X_{1,1} - X_{1,1}') 
\le X'  + (1/2)( X_{1,1} - X_{1,1}')  \]
The probabilities of the events in the display above, conditioned on $ U_k \in \hat{Z}_a(k-1)$, are the following: 
\begin{align*}
|\hat{Z}_a| \cdot \Pr ( U_k \in A_{\rm inner} )  &\ =  X'_{1,1} \\
|\hat{Z}_a| \cdot \Pr ( U_k \in A_{\rm leaf}) & = X'_{1,1} \\
|\hat{Z}_a| \cdot \Pr( U_k \in C_{\rm leaf}) &= 2 X'_{2,1} \\
|\hat{Z}_a| \cdot \Pr( U_k \in  C_{\rm inner} ) &=  X'_{2,1} \\
|\hat{Z}_a| \cdot \Pr( U_k \in C \text{ and } W_k \in C_{\rm leaf} ) &= \frac{2}{3} X'_{2,1} .
\end{align*}
Combining these expressions (noting that the events above are disjoint), using the elementary bound $ \rho \le 1$, along with $ X_{1,1} < 4X'_{1,1}$ and $ X' < 6 X_{1,1} < 24 X'_{1,1}$ (using $\cK_{1,k}$), we have
\begin{multline*}
| \hat{Z}_a | \cdot \EE[ \Delta Y]  = | \hat{Z}_a | \cdot \EE[ S_1] +
 | \hat{Z}_a | \cdot \EE[ S_2] 
\ge - X' - \frac12 \left( X_{1,1} -  X'_{1,1} \right) + (2 + \xi_2) X'_{1,1} -  \left(\frac{11 \xi_2}{3} \right) X'_{2,1} \\
\ge -24 X_{1,1}' - 2 X_{1,1}' + X_{1,1}'\left( \frac{5}{2} + \xi_2 \right) - X_{2,1}'\left(\frac{11 \xi_2}{3}\right) 
 \ge 2 X_{1,1}',
\end{multline*}
using the lower barrier failure assumption $X_{1,1}' > \xi_2 X_{2,1}'$ and the definition $ \xi_2 = 30$, in the last step. We conclude that $ X'_{2,1}$ has a $ \cK_{1,k}$-lower-barrier at $ \frac{1}{\xi_2} X'_{1,1}$, as desired.

Now consider $ 2 \le b \le a-1 $. Let $\cK_{b,k}$ be the event
$$  X_{b-1,1}'(k) < \left( \xi_b + \frac{ \xi_b - \xi_{b+1}}{b-1} \right) X_{b,1}'(k) \quad \Leftrightarrow \quad 
(b-1) X_{b-1,1}'(k) < \left( \xi_b (b-1)  + \xi_b - \xi_{b+1} \right) X_{b,1}'(k).$$
We show that $ X'_{b+1,1}$ has 
a $ \cK_{b,k}$-lower-barrier at $ \frac{1}{\xi_{b+1}} X'_{b,1}$.
Define 
\[ Y(\ell) = \xi_{b+1} X'_{b+1,1}(\hat{i}_\ell) - X_{b,1}'( \hat{i}_\ell),    \]
where $ \hat{i}_\ell = \hat{i}_{\ell,a}$.
Note that $Y$ changes on step $k$ if we have one of the following
events at step $k$: (i) a vertex moves from $ X'_{b-1,1}$ to $ X'_{b,1}$, (ii) 
a vertex in $ X'_{b,1}$ leaves this set without moving to $ X'_{b+1,1}$, (iii) a vertex
moves from $ X'_{b,1}$ to $ X'_{b+1,1}$ and (iv) a vertex exits $ X'_{b+1,1}$. Note that these four events are disjoint 
as a vertex in the inner tree can have at most one neighbor in
$ X'_{b-1,1} \cup X'_{b,1} \cup X'_{b+1,1}$. Considering these four events in turn we observe
\begin{align*}
| \hat{Z}_{a} |\cdot \Pr( \Delta Y = -1 ) & = \left(b-1 \right) X'_{b-1,1} 
\\
| \hat{Z}_{a} | \cdot \Pr(  \Delta Y = 1 ) & = \left( 1 + \frac{b}{b+1} \right) X'_{b,1}\\
| \hat{Z}_{a} |\cdot \Pr(   \Delta Y =  \xi_{b+1} + 1 ) & = b X'_{b,1} \\
| \hat{Z}_{a} | \cdot \Pr( \Delta Y = - \xi_{b+1}) & = \left(b+2 + \frac{b+1}{b+2}  \right) X'_{b+1,1}.
\end{align*}
Combining these expressions and applying the barrier condition $ \xi_{b+1} X_{b+1,1}' < X_{b,1}'$ we have
\begin{align*}
| \hat{Z}_{a} | \cdot &\EE[ \Delta Y \mid \cK_{a,b} \wedge Y(\ell) < 0] \\ 
& \ge X'_{b,1} \left[ - \xi_b \left(b - 1 \right) - \xi_b + \xi_{b+1}
+ 2 - \frac{1}{b+1} + b(\xi_{b+1} +1) - \left( b + 3 - \frac{1}{b+2}  \right)
\right] \\
& = X_{b,1}' \left[ - \xi_b(b-1)  + b \xi_{b+1} - 1 + \frac{1}{b+2}- \frac{1}{b+1} - (\xi_b - \xi_{b+1}) \right] \\
& =  X_{b,1}' \left[\xi_b - \xi_{b+1} - (\xi_b - \xi_{b+1})\right] \\
& = 0.
\end{align*}
We conclude that  $ X_{b+1,1}'$ has a $ \cK_{b,k}$-lower-barrier at $ \frac{1}{ \xi_{b+1}} X'_{b,1}$, as desired.

With the barrier conditions established, we now prove the Claim by induction on $b$. First
note that \Cref{lem:barrier} gives
\[ \Pr\left(\exists t \ge T_2 \text{ such that } \xi_2 X'_{2,1}(\hat{i}_{t,a})< X'_{1,1}(\hat{i}_{t,a}) - t^{3/4} \right) \le \Pr\left( \bigcup_{k \ge \hat{i}_{\sqrt{T_2},a}} \overline{\cK_{1,k}}\right) + e^{ -\Omega(\sqrt{T_2})}  = o_N(1), 
\]
where we use $ \sqrt{T_2} = \omega_N(1) $ and Claims~\ref{cl:oneone}~and~\ref{cl:oneoneprime} to get the final bound.
Now, let $ 3 \le b \le a $ and assume the Claim holds for smaller values of $b$. Applying \Cref{lem:barrier} we have
\[
\Pr\left( \exists t \ge T_b \text{ such that } \xi_b X'_{b,1}(\hat{i}_{t,a})< X'_{b-1,1}(\hat{i}_{t,a}) - t^{3/4} \right) \le \Pr\left( \bigcup_{k \ge \hat{i}_{\sqrt{T_{b}},a}} \overline{\cK_{b-1,k}} \right) + e^{- \Omega( \sqrt{ T_{b}})} = o_N(1),
\]
Where we use the inductive assumption, $ \sqrt{T_b} = T_{b-1} = \omega_N(1)$, and Claims~\ref{cl:oneone},~\ref{cl:oneoneprime}~and~\ref{cl:taX} to get the final bound.

\end{proof}

We are now ready to prove \eqref{eq:theory:degree sequence:Pr}. Fix $a$, consider $N$ large, set $T = \log N$ and consider $ n \ge N$. Note that $\xi_b \le 1+59/b \le e^{59/b}$ so
\[
\prod_{2 \le b \le a}  \xi_b \le \exp\biggpar{59 \sum_{2 \le b \le a}\frac{1}{b}} \le a^{59}.
\]
Observe that if $(6 + a)X(n) \ge t_a(n) \ge t(n) \ge \log N$ and 
\[ X'_{b,1}(n) > \frac{1}{\xi_b} \left( X'_{b-1,1}(n) - t_a(n)^{3/4} \right) \qquad
\text{ for } 2 \le b \le a,\] then 
we have
\[X_{a,1}'(n) > X_{1,1}'(n)\prod_{b = 2}^{a} \frac{1 - o_N(1)}{\xi_b} > X_{1,1}'(n)a^{-59}/2,\]
where the $(1 - o_N(1))$ term uses $t_a(n) = O(X(n))$ via \Cref{cl:taX} and inductively $X_{b,1}'(n)  = \Omega( X(n)) = \omega_N(1)$.
If additionally $24X_{1,1}'(n) \ge 6X_{1,1}(n) > X(n)$, then
\[X_{a,1}'(n) > X(n)a^{-59}/48.\]
Thus letting $c = 1/48$ and $C = 59$ and $ T_1 =\log \log n$, we have
\[\begin{split}
& \Pr\left( \exists n \ge N \text{ such that } X'_{a,1}(n) \le X(n) \cdot c/a^{C}\right)\\
& \qquad \le \Pr\bigl(t(N) <  T\bigr) \; + \; \Pr(\exists k \ge T \text{ s.t\ } X_{1,1}(k) < 0.17X(k)) \; + \; \Pr(\exists k \ge T \text{ s.t\ } X_{1,1}'(k) \leq X_{1,1}(k)/4) \\ & \qquad \qquad \qquad \Pr( \exists k \ge T \text{ such that } t_a(k) >  (6 + a)X(k) ) \\
& \qquad \qquad \qquad
+\sum_{b=2}^a \Pr\Bigl(\exists t\ge T \text{ s.t.\ } \xi_b X'_{1,b}(\hat{i}_{t,a}) <  X'_{1,b-1}(\hat{i}_{t,a}) - t^{3/4}\Bigr) .
\end{split} \]
The sum of the probabilities on the r.h.s.\ tend to zero as $N\rightarrow \infty$ by Claims~\ref{cl:X versus t}, \ref{cl:oneone},~\ref{cl:oneoneprime},~\ref{cl:aa-1},~\ref{cl:tatime},~and~\ref{cl:taX}.

\section{Size of the inner tree: upper bound}\label{sec:SizeInnerTree:Upper}
In this section we prove the upper bound of Theorem~\ref{theory:inner}, which concerns the number $X(n)$ of vertices in the inner tree~$I_n$. 
To this end it suffices (cf.~Lemma~\ref{lem:as}) to prove that
\begin{equation}\label{eq:theory:inner:Pr:upper}
\lim_{N \to \infty} \Pr\left( \exists n \ge N \text{ such that } X(n) \ge n^{0.64}\right) = 0 .
\end{equation}

The martingale drift arguments in this section are completely self-contained, i.e., do not rely on earlier sections. 
Recall that~$(\cF_n)_{n \ge 3}$ denotes the natural filtration generated by the random friend tree process, so that $T_n$ is $\cF_n$-measurable. 
For mathematical convenience we henceforth always tacitly assume $n \ge 3$, noting that $X(3)=|I_3|=1$.
Furthermore, we use the abbreviation 
\[
\Gamma_n(v) = \bigcpar{w \in T_n: \text{$w$ is a neighbor of $v$ in $T_n$}}
\]
for the set of all neighbors of~$v$ in the random friend tree~$T_n$, and also use the abbreviation
\[
L_n = T_n \setminus I_n = \bigcpar{w \in T_n: \text{$w$ has one neighbor in $T_n$}}
\]
for the set of leaves of $T_n$ (i.e., all vertices with degree one in~$T_n$).
To avoid clutter, we then define 
\[
I_{v,n} = |\Gamma_n(v) \cap I_n|, \qquad L_{v,n} = |\Gamma_n(v) \cap L_n|, \qquad D_{v,n} = |\Gamma_n(v)|, 
\]
which in concrete words denote the number of neighbors of $v$ in the inner tree $I_n$, in the set $L_n$ of leaves of $T_n$, and in the random friend tree $T_n$, respectively (for the reader wondering why we here write~$L_{v,n}$ instead of~$L_n(v)$ as in earlier sections: the point is that this will make the expressions in Section~\ref{sec:upper:drift} easier to parse).

\subsection{Auxiliary random variable with controlled drift}\label{sec:upper:drift}
With foresight, for $n \ge 3$ we define the following auxiliary random variable:
\begin{equation}\label{defs:Yn}
Y_n = \sum_{v \in I_n}f\bigpar{I_{v,n} , \:  D_{v,n} }, 
\qquad \text{ with } \qquad f(c,d) = 9-\frac{4c+3}{d}.
\end{equation}
Noting that all inner tree vertices $v \in I_n$ satisfy $0 \le I_{v,n}  \le D_{v,n}$ and $D_{v,n} \ge 2$,  it follows that 
\begin{equation}\label{eq:Y:range}
\frac{7}{2} X(n) \le Y_n \le 9 X(n) \le 9n.
\end{equation}
In this section we verify that $Y_n$ satisfies 
\begin{equation}\label{eq:delta:Y:target}
\EE[Y_{n+1}-Y_n \mid \cF_n] \le \frac{\lambda Y_n}{n}
\qquad \text{ for } \qquad \lambda = 7/11 \approx 0.636.
\end{equation}
In some sense the concrete definitions of $Y_n$ and $\lambda$ are already a significant part of the proof, as checking that they indeed satisfy the desired inequalities is tedious, but conceptually somewhat routine. 

To analyze the one-step change $Y_{n+1}-Y_{n}$, note that there are two cases in each step. 
In the first case the new vertex attaches to a leaf vertex~$w \in L_n$.
Writing $v$ for the unique neighbor of $w$ in~$T_n$, note that $v \in I_n$ (which is true for~${n \ge 3}$, but not~${n=2}$ where the two leaves in~$L_2$ are neighbors). 
The vertex~$w$ thus joins the inner tree $I_{n+1}$, with $I_{w,n+1}=1$ and $D_{w,n+1}=2$. 
Furthermore, for vertex~$v$ we have $I_{v,n+1}  = I_{v,n} +1$ and $D_{v,n+1} =D_{v,n} $. 
Hence 
\begin{equation}\label{def:Y:change:1}
\begin{split}
Y_{n+1}-Y_n = f(1,2)+f\bigpar{I_{v,n} +1, \: D_{v,n} }-f\bigpar{I_{v,n} , \: D_{v,n} } = \frac{11}{2}-\frac{4}{D_{v,n} }. 
\end{split}
\end{equation}
In the second case the new vertex attaches to an inner-tree vertex~$v\in I_n$. Then $I_{v,n+1} =I_{v,n} $ and $D_{v,n+1} =D_{v,n} +1$, so that 
\begin{equation}\label{def:Y:change:2}
\begin{split}
Y_{n+1}-Y_n = f\bigpar{I_{v,n} , \: D_{v,n}+1}-f\bigpar{I_{v,n} , \: D_{v,n}} = \frac{4I_{v,n} +3 }{D_{v,n} (D_{v,n} +1)}. 
\end{split}
\end{equation}
To calculate the expected one-step change $\EE[Y_{n+1}-Y_n \mid \cF_n]$, we need to take the conditional probabilities of these two events into account.
For a fixed inner tree vertex~$v \in I_n$, the probability that the new vertex attaches to one of the leaf-neighbors of~$v$ equals $\frac{1}{n} \cdot \frac{L_{v,n}}{D_{v,n}}$, and the probability that the new vertex attaches directly to~$v$ equals $\sum_{w \in \Gamma_n(v)} \frac{1}{n} \cdot \frac{1}{D_{w,n}}$. 
By averaging, it follows that 
\begin{equation}\label{eq:delta:Y:0}
\begin{split}
& \EE[Y_{n+1}-Y_n \mid \cF_n] = \sum_{v \in I_n}\Biggsqpar{\frac{1}{n} \cdot \frac{L_{v,n}}{D_{v,n}} \cdot \biggpar{\frac{11}{2}-\frac{4}{D_{v,n} }} + \sum_{w \in \Gamma_n(v)} \frac{1}{n} \cdot \frac{1}{D_{w,n}} \cdot \frac{4I_{v,n} +3 }{D_{v,n} (D_{v,n} +1)}}.
\end{split}
\end{equation}
For~$v \in I_n$, note that leaf neighbors $w \in \Gamma_n(v) \cap L_n$ have degree  $D_{w,n}=1$, and that inner tree neighbors $w \in \Gamma_n(v) \cap I_n$ have degree $D_{w,n} \ge 2$. 
Recalling that $I_{v,n}=|\Gamma_n(v) \cap I_n|$, we therefore have
\[
\sum_{w \in \Gamma_n(v)} \frac{1}{D_{w,n}}  \le 1 \cdot L_{v,n} + \frac{1}{2} \cdot I_{v,n} =  D_{v,n} - \frac{1}{2} \cdot I_{v,n}.
\]
Inserting this estimate into~\eqref{eq:delta:Y:0} we obtain
\begin{equation}\label{eq:delta:Y:1}
\begin{split}
\EE[Y_{n+1}-Y_n \mid \cF_n ] & \le \frac{1}{n}\sum_{v \in I_n}\Phi\bigpar{I_{v,n}, \: D_{v,n}},
\end{split}
\end{equation}
where we used 
the following function (defined for integers~$0 \le c \le d$ with $d \ge 2$): 
\begin{equation}\label{def:Phi}
\Phi(c,d) = \Bigpar{1-\frac{c}{d}} \Bigpar{\frac{11}{2}-\frac{4}{d}} + \frac{4c+3}{d(d+1)} \Bigpar{d-\frac{c}{2}}.
\end{equation}
We now record the following convenient upper bound, tight when $(c,d)=(1,2)$, which together with~\eqref{eq:delta:Y:1} and the definition~\eqref{defs:Yn} of~$Y_n$ readily establishes the desired drift estimate~\eqref{eq:delta:Y:target}. 
\begin{cl}\label{cl:Phi:711bound}
For all integers $0 \le c \le d$ with $d \ge 2$, we have $\Phi(c,d) \le \lambda f(c,d)$.
\end{cl}
\begin{proof}
Writing $\lambda f(c,d) - \Phi(c,d) = g(c,d)/[22 d^2(d+1)]$ with 
\[
g(c,d) = 44c^2d-23cd^2+10cd-88c+5d^3-15d^2+46d,
\]
it remains to show that $g(c,d) \ge 0$. 
In the case $d=2$, for each $c \in \{0,1,2\}$ we obtain
\[
g(c,2) = 8 (c-1)(11c-9) \ge 0 .
\]
In the remaining case $d \ge 3$, 
by writing $x=d-3 \ge 0$ and $y = c-1$ one can check that 
\begin{equation}\label{eq:gcd:decomp}
g(c,d) =  \frac{1}{20}x (10x-23y)^2 + \frac{351}{20}xy^2 + (10y-2x)^2 + y(32y-1) + (3x^2+7x+5). 
\end{equation}
Noting that $y(32y-1) \ge 0$ (by distinguishing $y \in \{-1,0\}$ and $y \ge 1$), the point is that all terms on the right-hand side of~\eqref{eq:gcd:decomp} are non-negative, completing the proof of Claim~\ref{cl:Phi:711bound}. 
\end{proof}

Finally, inspecting~\eqref{def:Y:change:1}--\eqref{def:Y:change:2}, 
since all inner-tree vertices~$v \in I_n$ satisfy $D_{v,n} \ge 2$ we obtain, say, 
\begin{equation}\label{eq:Y:change}
Y_{n+1}-Y_n \in [0,6].
\end{equation}

\subsection{Supermartingale construction and upper bound proof}
With foresight, for $n \ge 3$ we define the following transformation of $Y_n$:
\begin{equation}\label{def:Zn}
Z_n = \frac{Y_n}{\nu_n} \qquad \text{ with }\qquad \nu_n = \prod_{2 \le i < n}\Bigpar{1 + \frac{\lambda}{i}} =  \Theta(n^{\lambda}).
\end{equation}
Combining~\eqref{eq:Y:range} and~\eqref{eq:Y:change}, using $\lambda \cdot 9 \le 6$ it follows that the one-step changes satisfy 
\begin{equation}\label{eq:Z:change}
Z_{n+1}-Z_n = \frac{1}{\nu_{n+1}} \biggpar{Y_{n+1}-Y_n - \frac{\lambda Y_n}{n}} \in \biggsqpar{\frac{-6}{\nu_{n+1}}, \: \frac{6}{\nu_{n+1}}}. 
\end{equation}
Furthermore, combining~\eqref{eq:Z:change} with the drift estimate~\eqref{eq:delta:Y:target} yields  
\begin{equation}\label{eq:delta:Z:0}
\EE[Z_{n+1}-Z_n \mid \cF_n] = \frac{1}{\nu_{n+1}}   \biggpar{\EE[Y_{n+1}-Y_n \mid \cF_n] - \frac{\lambda Y_n}{n}} \le 0 ,
\end{equation}
establishing that $(Z_n)_{n \ge 3}$ is a supermartingale. 
Setting $K_{n}=6/\nu_{n+1}$, the one-step changes deterministically satisfy $|Z_{n+1}-Z_n| \le K_n$. Furthermore, $\nu_n= \Theta(n^{\lambda})$ and $2\lambda > 1$ imply $\sum_{n \ge 3}K_n^2 = \Theta(1)$. 
Using a variant of Azuma-Hoeffding for supermartingales (see, e.g.,~\cite[Remark~10]{W2016TBD}) we readily obtain that 
\begin{equation}\label{eq:Z:azuma}
\Pr\bigpar{Z_n \ge Z_3 + t} \le
\exp\left\{ -   \frac{\Omega(t^{2})}{\sum_{3 \le k \le n}K_k^2}\right\} \le e^{ -\Omega(t^2)}.
\end{equation}
Using~\eqref{eq:Y:range} and $\nu_{n}=\Theta(n^{\lambda})$  there is a constant $A>0$ such that, for all sufficiently large $n$, 
\[
X(n) \le \frac{2}{7}Y_n = \frac{2}{7}\nu_{n}Z_n \le A n^{\lambda} Z_n . 
\]
Since $\lambda \le 0.637$ and $Z_3 = Y_3/\nu_3 \le f(0,2) = 15/2$, using~\eqref{eq:Z:azuma} it follows for sufficiently large~$N$~that 
\begin{equation}\label{eq:X:Z:union:bound}
\begin{split}
\Pr\left( \exists n \ge N \text{ such that } X(n) \ge n^{0.64}\right) 
& \le \Pr\left( \exists n \ge N \text{ such that } Z_n \ge Z_3 + n^{0.001}\right)\\
& \le \sum_{n \ge N}e^{ -\Omega(n^{0.002})} \le e^{ -\Omega(N^{0.002})}, 
\end{split}
\end{equation}
which tends to $0$ as $N \to \infty$.
This completes the proof of~\eqref{eq:theory:inner:Pr:upper} and thus the upper bound in Theorem~\ref{theory:inner}, as discussed.

\bigskip
\noindent{\bf Acknowledgements.} 
LW is grateful to Sid~Redner for bringing~\cite{KR} to his attention, and thanks Benedikt~Stufler for a helpful discussion. 

\bigskip
\noindent {\bf AI Disclosure.} This work is entirely human generated. Generative AI models were only used 
for literature review and to write code for sampling the Random Friend Tree; this data informed 
our proof of \Cref{theory:anti}.

\bibliography{RF}

@article{AF,
 ISSN = {10505164},
 URL = {http://www.jstor.org/stable/23473209},
 author = {Louigi Addario-Berry and Kevin Ford},
 journal = {The Annals of Applied Probability},
 number = {1},
 pages = {283--307},
 publisher = {Institute of Mathematical Statistics},
 title = {{P}OISSON—{D}IRICHLET BRANCHING RANDOM WALKS},
 urldate = {2026-02-24},
 volume = {23},
 year = {2013}
}

@article{ballot,
  title={Four proofs of the ballot theorem},
  author={Renault, Marc},
  journal={Mathematics magazine},
  volume={80},
  number={5},
  pages={345--352},
  year={2007},
  publisher={Taylor \& Francis}
}

@article{ABDDKL,
  author  = {Addario-Berry, Louigi and
             Briend, Simon and
             Devroye, Luc and
             Donderwinkel, Serte and
             Kerriou, C{\'e}line and
             Lugosi, G{\'a}bor},
  title   = {Random Friend Trees},
  journal = {Random Structures \& Algorithms},
  year    = {2026},
  volume  = {69},
  number  = {1},
  pages   = {e70082},
}

@article{SK,
title = {Scale-free networks generated by random walkers},
journal = {Physica A: Statistical Mechanics and its Applications},
volume = {341},
pages = {80--86},
year = {2004},
issn = {0378-4371},
doi = {https://doi.org/10.1016/j.physa.2004.04.110},
url = {https://www.sciencedirect.com/science/article/pii/S0378437104005503},
author = {Jari Saram\"aki and Kimmo Kaski},
}

@article{CJ,
author = {Chris Cannings and Jonathan Jordan},
title = {{Random walk attachment graphs}},
volume = {18},
journal = {Electronic Communications in Probability},
publisher = {Institute of Mathematical Statistics and Bernoulli Society},
pages = {1--5},
year = {2013},
doi = {10.1214/ECP.v18-2518},
URL = {https://doi.org/10.1214/ECP.v18-2518}
}

@article{KR,
doi = {10.1088/1742-5468/aa7a3f},
url = {https://doi.org/10.1088/1742-5468/aa7a3f},
year = {2017},
publisher = {IOP Publishing and SISSA},
volume = {2017},
number = {7},
pages = {073405},
author = {Krapivsky, P L and Redner, S},
title = {Emergent network modularity},
journal = {Journal of Statistical Mechanics: Theory and Experiment}
}

@article{BRST,
    AUTHOR = {Bollob\'as, B\'ela and Riordan, Oliver and Spencer, Joel and
              Tusn\'ady, G\'abor},
     TITLE = {The degree sequence of a scale-free random graph process},
   JOURNAL = {Random Structures \& Algorithms},
    VOLUME = {18},
      YEAR = {2001},
    NUMBER = {3},
     PAGES = {279--290}
}

@article {BR,
    AUTHOR = {Bollob\'as, B\'ela and Riordan, Oliver},
     TITLE = {The diameter of a scale-free random graph},
   JOURNAL = {Combinatorica},
    VOLUME = {24},
      YEAR = {2004},
    NUMBER = {1},
     PAGES = {5--34}
     }

@article {P,
    AUTHOR = {Pittel, Boris},
     TITLE = {Note on the heights of random recursive trees and random
              {$m$}-ary search trees},
   JOURNAL = {Random Structures \& Algorithms},
    VOLUME = {5},
      YEAR = {1994},
    NUMBER = {2},
     PAGES = {337--347}
}

@article{W2016TBD,
  author  = {Warnke, Lutz},
  title   = {On the Method of Typical Bounded Differences},
  journal = {Combinatorics, Probability and Computing},
  volume  = {25},
  number  = {2},
  pages   = {269--299},
  year    = {2016},
  doi     = {10.1017/S0963548315000103}
}

@book{Vershynin2018,
  author    = {Vershynin, Roman},
  title     = {High-Dimensional Probability:
               An Introduction with Applications in Data Science},
  edition   = {First},
  series    = {Cambridge Series in Statistical and Probabilistic Mathematics},
  volume    = {47},
  publisher = {Cambridge University Press},
  year      = {2018},
  isbn      = {978-1-108-41519-4},
  doi       = {10.1017/9781108231596}
}

@article{RWBSR,
  author        = {Riordan, Oliver and Warnke, Lutz},
  title         = {The phase transition in bounded-size {Achlioptas} processes},
  journal       = {Memoirs of the American Mathematical Society},
  year          = {forthcoming},
  note          = {Accepted for publication},
  eprint        = {1704.08714},
  archivePrefix = {arXiv},
  primaryClass  = {math.PR},
  url           = {https://arxiv.org/abs/1704.08714}
}

@article {shameless,
    AUTHOR = {Bohman, Tom},
     TITLE = {The triangle-free process},
   JOURNAL = {Advances in Mathematics},
    VOLUME = {221},
      YEAR = {2009},
    NUMBER = {5},
     PAGES = {1653--1677}
}
\bibliographystyle{plain}

\begin{appendix}
\section{Appendix}

\subsection{Eventually almost surely}\label{sec:eas}
For the reader's convenience, we here record the following well-known equivalent reformulation of eventually almost surely.
\begin{lem}\label{lem:as}
Given events $(\cB_n)_{n \ge 3}$, the assertion that $\cB_n$ holds eventually almost surely is equivalent~to
\begin{equation}
\lim_{N \to \infty}\Pr\bigpar{\exists n \ge N \text{ such that } \overline{\cB_n} \text{ holds}} = 0.
\end{equation}
\end{lem}
\begin{proof}
For $N \ge 3$ define 
\[
\cE_{N}=\bigcup_{n \ge N}\overline{\cB_n} = \bigcpar{\exists n \ge N \text{ such that \ } \overline{\cB_n} \text{ holds}}.
\]
Since $\cE_{N+1} \subseteq \cE_N$, the sequence $(\cE_N)_{N \ge 3}$ is decreasing.
Hence continuity from above gives 
\[
\lim_{N \to \infty}\Pr(\cE_N)  =  \Pr\Bigpar{\bigcap_{N \ge 3} \cE_N} = \Pr\bigpar{\overline{\cB_n} \text{ infinitely often}} = 1 -\Pr\bigpar{\cB_n \text{ eventually}}.
\]
Therefore $\Pr(\cE_N) \to 0$ as $N \to \infty$ is equivalent to $\Pr(\text{$\cB_n$ eventually})=1$, as claimed.
\end{proof}

\subsection{Concentration inequality for submartingales}\label{sec:concentration}
The following convenient concentration inequality for submartingales can be deduced from Freedman-type martingale inequalities (see, e.g.,~\cite[Remark~10]{W2016TBD}, by bounding the conditional variances). As far as we are
aware estimates of this form first appeared in work of the first author \cite{shameless}.
For concreteness, we include an elementary self-contained proof.
\begin{lem}\label{lem:subb}
Let $0 \equiv A_0, A_1, \dots$ be a submartingale with  $-\eta_i \le A_{i}-A_{i-1} \le N_i$ for each $i \ge 1$, where the parameters $\eta_i,N_i>0$ are deterministic. Then, for any $a>0$, we have 
\[ \Pr(A_m < - a) \le \exp \left\{ - \frac{ a^2}{ 2 \sum_{i=1}^m \eta_i (N_i+ \eta_i)}\right\}. \]
\end{lem}
\begin{proof}
Let $B_m = A_m - A_{m-1}$ and let
$\lambda > 0$ be some fixed real number.  For ease of notation set $N = N_m$ and $  \eta= \eta_m$. We have
\begin{equation*}
\begin{split}
\EE \left[ e^{-\lambda A_m} \right]
& = \EE \left[ e^{ - \lambda A_{m-1}} \EE \left[ e^{-\lambda B_m} \mid \cF_{m-1} \right] \right] \\
& \le \EE \left[ e^{ - \lambda A_{m-1}} \EE \left[ \frac{ B_m + \eta}{ N + \eta} e^{-\lambda N }
+ \frac{ N - B_m}{N+ \eta} e^{\lambda \eta} \mid \cF_{m-1} \right] \right] \\
& =  \EE \left[ e^{ - \lambda A_{m-1}}
\left(\left( \frac{ \eta}{ N + \eta} e^{ -N \lambda} + \frac{ N}{ N + \eta} e^{\eta \lambda} \right)- 
\frac{ e^{ \lambda \eta} - e^{ - \lambda N}}{N+ \eta} \EE[ B_m \mid \cF_{m-1}]  \right) \right] \\
& \le \left[ \frac{ \eta}{ N + \eta} e^{ -N \lambda} + \frac{ N}{ N + \eta} e^{\eta \lambda} \right] \cdot \EE \left[ e^{ - \lambda A_{m-1}} \right].
\end{split}
\end{equation*}
Next, we set $p = \frac{\eta}{N+ \eta} = \frac{ \eta_m}{ N_m + \eta_m}  $ and observe
\begin{align*} \frac{ \eta}{ N + \eta} e^{ -N \lambda}
+ \frac{ N}{ N + \eta} e^{\eta \lambda}  &= 
e^{\eta \lambda }\left( p e^{-N \lambda - \eta \lambda } + (1-p) \right)
\le e^{\eta \lambda }e^{ p(  e^{-N \lambda - \eta \lambda } - 1)} \\
& \le e^{\eta \lambda }e^{ p( -\lambda( N + \eta) + \lambda^2 (N+\eta)^2/2)}
= e^{ \lambda^2 \eta (N+\eta)/2  }.
\end{align*}
(Note that we use $x \ge 0$ implies $e^{-x} \le 1 - x + x^2/2$.)
We have shown
\[  \EE \left[ e^{-\lambda A_m} \right] \le e^{ \lambda^2 \eta_m (N_m+\eta_m)/2 } \cdot \EE \left[ e^{ - \lambda A_{m-1}} \right].  \]
Iterating this observation yields
\[  \EE \left[ e^{-\lambda A_m} \right]  \le \exp \left\{ \frac{ \lambda^2}{2} \sum_{i=1}^m \eta_i( N_i+ \eta_i)    \right\}. \]
Markov's inequality now implies
\[ \Pr( A_m < -a) \le \exp \left\{ -\lambda a + \frac{ \lambda^2}{2} \sum_{i=1}^m \eta_i( N_i+ \eta_i)    \right\}. \]
Setting \[\lambda =  \frac{a}{ \sum_{i=1}^m  \eta_i  (N_i+\eta_i) },  \] we get the desired
result. 
\end{proof}

\small

\end{appendix}

\end{document}